\documentclass[11pt,leqno]{amsart}
\usepackage[T1]{fontenc}
\usepackage{lmodern}
\usepackage[margin=27mm,headheight=15pt]{geometry}
\usepackage{amsmath,amssymb,amsthm,mathtools,mathrsfs,esint}
\usepackage{booktabs,longtable,array,enumitem,microtype}
\usepackage{hyperref}
\hypersetup{hidelinks,pdftitle={Compactness for the sigma2-Yamabe Problem in Dimensions 5 to 26},pdfauthor={Bin Deng, Han Lu, Juncheng Wei, Zikai Ye}}
\setlist{topsep=5pt,itemsep=3pt,parsep=0pt}
\numberwithin{equation}{section}

\newtheorem{theorem}{Theorem}[section]
\newtheorem{proposition}[theorem]{Proposition}
\newtheorem{lemma}[theorem]{Lemma}
\newtheorem{corollary}[theorem]{Corollary}
\theoremstyle{remark}
\newtheorem{remark}[theorem]{Remark}
\title[Compactness for the $\sigma_2$-Yamabe problem]{Compactness for the $\sigma_2$-Yamabe Problem\\
in dimensions $5\leq n\leq26$}

\author{Bin Deng}
\address{(B. Deng) School of Mathematics and Statistics, Wuhan University,
Wuhan 430072, Hubei, P.R. China}
\email{dbmath@whu.edu.cn}
\author{Han Lu}
\address{(H. Lu) School of Mathematics and Statistics, Henan University,
Kaifeng 475004, China}
\email{hlu@henu.edu.cn}

\author{Juncheng Wei}
\address{(J. Wei) Department of Mathematics, The Chinese University of Hong Kong, Shatin, N.T., Hong Kong}
\email{wei@math.cuhk.edu.hk}

\author{Zikai Ye}
\address{(Z. Ye) Department of Mathematics, Uppsala University, 751 06 Uppsala, Sweden}
\email{zikai.ye@math.uu.se}

\begin{document}
\let\eqalias\label

\begin{abstract}
We prove that the set of positive solutions of the normalized $\sigma_2$-Yamabe equation on a smooth closed connected Riemannian manifold $(M^n,g)$ is compact in $C^\infty(M)$ if $5\leq n\leq26$, $[g]$ contains a strictly $\Gamma_2^+$-admissible metric and $(M,[g])$ is not conformally diffeomorphic to the round sphere. In view of the noncompactness examples of Deng-Lu-Wei~\cite{DLW} for $n\geq27$, the dimension bound is sharp. The proof combines a local Pohozaev estimate with a weighted divergence identity for the first Newton tensor of the limiting metric. In particular, our proof does not rely on the positive mass theorem.
\end{abstract}
\maketitle
\vspace*{-1.5\baselineskip}
\begingroup
\fontsize{9.5}{10.4}\selectfont
\tableofcontents
\endgroup
\clearpage

\section{Introduction}\label{sec:introduction}
Let $(M^n,g)$ be a smooth closed connected Riemannian manifold of dimension $n>4$. For a symmetric matrix or a self-adjoint endomorphism $B$, let
\begin{equation*}
\sigma_2(B)=\frac{1}{2}\left((\operatorname{tr}B)^2-|B|^2\right) \quad\text{and}\quad \Gamma_2^+=\{B:\operatorname{tr}B>|B|\}.
\end{equation*}
We say that $g$ is strictly $\Gamma_2^+$-admissible if its $\sigma_2$-curvature $\sigma_2(g^{-1}A_g)$ and its scalar curvature are both positive, or equivalently, if $g^{-1}A_g\in\Gamma_2^+$ on $M$, where
\begin{equation*}
A_g=\frac{1}{n-2}\left(\operatorname{Ric}_g-\frac{R_g}{2(n-1)}g\right)
\end{equation*}
is the Schouten tensor of $g$. We write $J_g=\operatorname{tr}_g A_g=\frac{R_g}{2(n-1)}$. The $\sigma_2$-Yamabe problem is to find a positive function $u$ such that $g_u=u^{\frac{8}{n-4}}g$ has constant $\sigma_2$-curvature.

Viaclovsky~\cite{Via} introduced the $\sigma_k$-Yamabe problem and studied its variational structure. The case $k=1$ is the classical Yamabe problem, which was solved through the work of Yamabe~\cite{Yamabe}, Trudinger~\cite{Trudinger}, Aubin~\cite{Aubin} and Schoen~\cite{Schoen}. For $k=2$, the equation is variational. For $k\geq3$, Branson-Gover~\cite{BG} proved that it is variational if and only if $g$ is locally conformally flat.

On locally conformally flat manifolds, Li-Li~\cite{LL1,LL} proved existence for all $k$ if the conformal class contains a $k$-admissible metric. For $2k\neq n$, Guan-Wang~\cite{GWflow} also obtained this result by a conformal flow.

For $k=2$ and $n=4$, Chang-Gursky-Yang~\cite{CGY1,CGY} proved existence if the Yamabe constant and the total $\sigma_2$-curvature are positive. They also obtained a priori estimates outside the round conformal class. For $n\geq5$, assume that $[g]$ contains a strictly $\Gamma_2^+$-admissible metric. Ge-Wang~\cite{GW} proved existence for $n\geq9$ if $M$ is oriented and $g$ is not locally conformally flat. Sheng-Trudinger-Wang~\cite{STW} proved existence for all $n\geq5$. Recently, Ge-Wang-Wei~\cite{GWW} proved that if the Yamabe constant and the $\sigma_2$-Yamabe constant are positive, then the latter is attained.

We are interested in the compactness of the set of positive solutions of
\begin{equation}\label{eq:main}
\sigma_2(g_u^{-1}A_{g_u})=\frac{n(n-1)}{8}\quad\text{on }M.
\end{equation}

Assume that $(M,[g])$ is not conformally diffeomorphic to the round sphere. For the classical Yamabe problem, Schoen~\cite{SchoenC} proved compactness on locally conformally flat manifolds. In general, compactness was proved for $3\leq n\leq5$ by Druet~\cite{Druet} and for $3\leq n\leq7$ by Li-Zhang~\cite{LZ} and independently by Marques~\cite{Marques}. Khuri-Marques-Schoen~\cite{KMS} proved compactness for $3\leq n\leq24$. The examples of Brendle~\cite{Brendle} and Brendle-Marques~\cite{BM} show that compactness fails in general for $n\geq25$.

For the $\sigma_k$-Yamabe problem,
Li-Li~\cite[Theorems 1.1 and 1.1$'$]{LL} proved compactness
on locally conformally flat manifolds. In general,
Gursky-Viaclovsky~\cite[Theorem 1.1]{GV} proved compactness
for $k>\frac{n}{2}$. The borderline case $k=\frac{n}{2}$
is covered by Li-Nguyen~\cite[Theorem 1.5]{LN}.
For Harnack inequalities for admissible metrics when
$k>\frac{n}{2}$, see Trudinger-Wang~\cite{TW}.

More generally, Li-Nguyen~\cite[Theorem 1.3]{LN} proved compactness
for a class of fully nonlinear Yamabe equations under a uniform
lower bound on the Ricci curvature of the solution metrics.
For the $\sigma_k$-Yamabe problem, this bound follows from
admissibility when $k\geq\frac{n}{2}$, but not when $k=2$
and $n>4$. More recently, Li-Nguyen~\cite[Theorem 1.1]{LNW}
established compactness for a general class of fully nonlinear
Yamabe equations assuming that $|W_g|>0$ on $M$ for $n\geq6$,
or that $|W_g|+|\nabla_g W_g|>0$ on $M$ for $n\geq8$.
Their proof uses a local blow-up analysis and does not rely
on a Pohozaev identity.

For each $n\geq27$, Deng-Lu-Wei~\cite[Theorem 1.1]{DLW} constructed a smooth metric on $\mathbb{S}^n$ which is not locally conformally flat. For this metric, \eqref{eq:main} has an unbounded sequence of positive admissible solutions. In this paper, we prove the following result.

\begin{theorem}\label{thm:full-range}\label{thm:odd-global-transfer}
Let $(M^n,g)$ be a smooth closed connected Riemannian manifold with \mbox{$5\leq n\leq26$}. Suppose that $[g]$ contains a strictly $\Gamma_2^+$-admissible metric and $(M,[g])$ is not conformally diffeomorphic to the round sphere. Then for every integer $k\geq0$, there exists a constant $C_k$ depending on $k$, $M$ and $g$, such that
\begin{equation*}
\|u\|_{C^k(M,g)}+\|u^{-1}\|_{C^k(M,g)}\leq C_k
\end{equation*}
for every smooth positive solution $u$ of \eqref{eq:main}. In particular, the set of all such solutions is compact in $C^\infty(M)$.
\end{theorem}

\begin{remark}
Recently, Chen-Gao-Wu~\cite[Theorem 1.1]{CGW} independently proved existence and compactness for the $\sigma_k$-Yamabe problem for $2\leq k\leq n$ and $n\leq N(k)$, assuming that $[g]$ contains a $k$-admissible metric and $(M,[g])$ is not conformally diffeomorphic to the round sphere. Here $N(k)$ is given in \cite[(1.7)]{CGW}. In particular, $N(2)=N(3)=26$. In \cite{CGWnoncompact}, they constructed noncompact examples for each $n>N(k)$.

Their proof of compactness does not use the variational structure of the equation. For $2k<n\leq N(k)$, they derive a local dilation identity and use the positive mass theorem. For $k=2$, we use formal self-adjointness to compute the mixed term in the Pohozaev identity and a weighted divergence identity to prove global rigidity. In a forthcoming paper, we extend our approach to establish compactness for the $\sigma_k$-Yamabe problem for $k\geq3$ and $2k<n\leq N(k)$, without using the positive mass theorem.
\end{remark}

Without loss of generality, we assume that $g$ is strictly $\Gamma_2^+$-admissible. Write
\begin{equation*}
f=\tfrac{4}{n-4}\log u\quad\text{and}\quad g_u=u^{\frac{8}{n-4}}g=e^{2f}g.
\end{equation*}
Then \eqref{eq:main} can be written as
\begin{equation}\label{eq:f-equation}
\sigma_2(g^{-1}A_{e^{2f}g})=\frac{n(n-1)}{8}e^{4f}.
\end{equation}
The Schouten tensor of $e^{2f}g$ is given by
\begin{equation}\label{eq:conformal}
A_{e^{2f}g}=A_g-\nabla_g^2f+df\otimes df-\frac{1}{2}|df|_g^2g.
\end{equation}

To prove Theorem~\ref{thm:full-range}, it suffices to obtain a uniform upper bound for $u$. Suppose that $\max_Mu_i\to\infty$ for a sequence of positive solutions $u_i$ of \eqref{eq:main}. After rescaling at a maximum point, the solutions converge to the standard bubble on every fixed ball. To separate the blow-up points, we need to show that the rescaled solutions decay at the same rate as the bubble on expanding balls.

We first apply the Pohozaev identity on a fixed ball. For $n\geq8$, maximizing over the unknown boundary data in the linearized problem gives a quadratic form in the Taylor coefficients of the metric in conformal normal coordinates. We use the assumption $n\leq26$ to prove that this quadratic form is negative definite. Averaging \eqref{eq:conformal} over spheres and using the convexity of $\Gamma_2^+$, we extend the Pohozaev estimate to larger radii and obtain the desired decay. The same estimate forces the lower order Taylor coefficients to vanish at each blow-up point.

Let $P$ be the set of blow-up points. After normalization, we obtain a complete metric $H$ on $M\setminus P$ with zero $\sigma_2$-curvature. For the first Newton tensor of $H$, we derive a weighted divergence identity whose right-hand side is nonnegative by the strict admissibility of $g$. The vanishing of the lower order Taylor coefficients yields a spherical mean estimate at each end, forcing the integral of this divergence to vanish. It follows that $A_H=0$ almost everywhere, so $H$ is Ricci-flat. Since each end is asymptotically Euclidean, the Bishop-Gromov volume comparison theorem implies that $(M\setminus P,H)$ is isometric to $\mathbb{R}^n$. Hence $(M,[g])$ is conformally diffeomorphic to the round sphere, a contradiction.

\subsection*{Acknowledgments}
The research of Bin Deng is partially supported by the China Postdoctoral Science Foundation (No.\ 2022M722474). 
Han Lu is partially supported by the China Postdoctoral Science Foundation (No.\ 2026M800893). Juncheng Wei was supported by National R\&D Program of China (No.\ 2022YFA1005602) and Hong Kong General Research Fund (No.\ 14303125) ``On Fujita equation in the critical or supercritical regime''. 

\section*{Methodology}
The authors used AI-assisted tools, principally ChatGPT 6 Astra, for brainstorming, literature searches and manuscript editing. The main difficulty, which is to show that the rescaled solutions decay at the same rate as the standard bubble on expanding balls, where the linearized operator may lose uniform ellipticity, was overcome in Sections~\ref{sec:general-actual-core} and~\ref{sec:outer-comparison} through discussions with ChatGPT 6 Astra. AI also assisted in the preparation of the manuscript, especially in searching the literature and checking the final manuscript for consistency and typos. In preparing the final manuscript, the authors thoroughly checked the arguments obtained from ChatGPT and rewrote them in their own words. The authors take full responsibility for all mathematical results and proofs.

\section{Blow-up normalization and local estimates}\label{sec:blowup-framework}

\begin{lemma}\label{lem:automatic-admissibility}
If $u$ is a positive solution of \eqref{eq:main}, then
\begin{equation*}
\operatorname{tr}_{g_u}A_{g_u}>|A_{g_u}|_{g_u}\quad\text{on }M.
\end{equation*}
\end{lemma}
\begin{proof}
Let $x_0$ be a maximum point of $u$. By \eqref{eq:conformal}, we have
\begin{equation*}
A_{g_u}(x_0)=A_g(x_0)-\nabla_g^2f(x_0)\geq A_g(x_0).
\end{equation*}
In particular, $\operatorname{tr}_gA_{g_u}(x_0)\geq \operatorname{tr}_gA_g(x_0)>0$. Since
\begin{equation*}
\bigl(\operatorname{tr}_gA_{g_u}\bigr)^2-|A_{g_u}|_g^2=\frac{n(n-1)}{4}e^{4f}>0\quad\text{on }M,
\end{equation*}
by connectedness we have $\operatorname{tr}_gA_{g_u}>|A_{g_u}|_g$ on $M$. Multiplying both sides by $e^{-2f}$ gives the conclusion.
\end{proof}

\subsection{Local estimates}
For a metric $e^{2f}g$ of constant $\sigma_2$-curvature $\kappa$, we need local bounds for $\nabla_g f$ and $\nabla_g^2 f$ which are independent of $\inf f$ and $\kappa^{-1}$.

\begin{lemma}\label{lem:basic-local}
Let $f$ be a smooth admissible solution of
\begin{equation*}
\sigma_2\bigl((e^{2f}g)^{-1}A_{e^{2f}g}\bigr)=\kappa\quad\text{in }B_{2r},
\end{equation*}
where $0<r\leq1$ and $0<\kappa\leq\kappa_{\max}$. If $\sup_{B_{2r}}e^f\leq A$, then
\begin{equation}\label{eq:local-log}
\sup_{B_r}\bigl(|\nabla_g f|_g^2+|\nabla_g^2 f|_g\bigr)\leq C(r^{-2}+A^2),
\end{equation}
where $C$ depends only on $n$, $\kappa_{\max}$, $\|g\|_{C^4(B_{2r})}$ and the ellipticity constants of $g$. If, in addition, $e^f\geq c>0$ and $\kappa\geq\kappa_0>0$, then
\begin{equation*}
\|f\|_{C^{k,\alpha}(B_{\frac{r}{2}})}\leq C_{k,\alpha}
\end{equation*}
for every integer $k\geq0$ and $0<\alpha<1$. Here $C_{k,\alpha}$ depends on $k$, $\alpha$, $n$, $r$, $c$, $A$, $\kappa_0$, $\kappa_{\max}$, $\|g\|_{C^{k+4}(B_{2r})}$ and the ellipticity constants of $g$.
\end{lemma}
\begin{proof}
The function $F(y)=f(ry)+\log r$ satisfies the same equation on $B_2$ with respect to the metric $g(r\,\cdot)$. Applying the local estimate of Guan-Lin-Wang~\cite[Theorem 1]{GLW} with $k=2$ and $l=0$ to $-F$ and scaling back, we obtain \eqref{eq:local-log}. See also Guan-Wang~\cite{GWlocal}.

If $e^f\geq c$ and $\kappa\geq\kappa_0$, let $B=g^{-1}A_{e^{2f}g}$. By the Cauchy-Schwarz inequality applied to the $n-1$ eigenvalues other than $\lambda_i(B)$, we have
\begin{equation}\label{eq:526-newton-ellipticity}
\begin{aligned}
\kappa_0 c^4&\leq \kappa e^{4f}=\sigma_2(B)\\
&\leq (\operatorname{tr}B)\bigl(\operatorname{tr}B-\lambda_i(B)\bigr)-\frac{n}{2(n-1)}\bigl(\operatorname{tr}B-\lambda_i(B)\bigr)^2\\
&\leq (\operatorname{tr}B)\bigl(\operatorname{tr}B-\lambda_i(B)\bigr).
\end{aligned}
\end{equation}
Since $B$ is bounded on $B_r$ by \eqref{eq:conformal} and \eqref{eq:local-log}, we obtain
\begin{equation*}
0<c_1\leq\operatorname{tr}B-\lambda_i(B)\leq C_1\quad\text{for }i=1,\dots,n.
\end{equation*}
Thus $\sqrt{\sigma_2}$ is uniformly elliptic on the range of $B$. Since $\sqrt{\sigma_2}$ is concave on $\Gamma_2^+$~\cite{CNS}, the Evans-Krylov estimate~\cite{Evans,Krylov} applied to the equation for $-f$ gives an interior $C^{2,\alpha}$ bound for $f$ for some $\alpha>0$. Differentiating the equation and applying the Schauder estimates~\cite{GT}, we obtain the higher order estimates.
\end{proof}

\subsection{Conformal normal coordinates}\label{sec:conformal-normal}

\begin{lemma}\label{lem:normal-coords}
For each $o\in M$, there exists a conformal metric $g_o=e^{2\chi_o}g$ with $\chi_o(o)=0$ and $d\chi_o(o)=0$ such that
\begin{equation*}
\operatorname{Ric}_{g_o}(o)=0\quad\text{and}\quad dR_{g_o}(o)=0.
\end{equation*}
In geodesic normal coordinates $\Xi_o(x)=\exp_o^{g_o}(x)$ at $o$, we have
\begin{equation*}
g_o(x)x=x,\quad |\log\det g_o(x)|\leq C_g|x|^n\quad\text{for all }x\in B_{2r_g}
\end{equation*}
and
\begin{equation*}
\|g_o\|_{C^{80}(B_{2r_g})}+\|\chi_o\circ\Xi_o\|_{C^{80}(B_{2r_g})}\leq C_g.
\end{equation*}
Here $r_g$ and $C_g$ are positive constants independent of $o$. The metrics and coordinate maps can be chosen to depend smoothly on $o$ in each local frame chart.

Write
\begin{equation*}
\log g_o(x)=\sum_{j=2}^{n-1}H_j(x)+O(|x|^n),
\end{equation*}
where $H_j$ is homogeneous of degree $j$. For $1\leq J<n$ and $|\alpha|\leq J+1$, we have
\begin{equation*}
\left|\partial^\alpha\left(\log g_o(x)-\sum_{j=2}^{J}H_j(x)\right)\right|\leq C_J|x|^{J+1-|\alpha|}.
\end{equation*}
Moreover,
\begin{equation}\label{eq:normal-tensors}
H_j(x)x=0\quad\text{and}\quad\operatorname{tr}H_j=0\quad\text{for }2\leq j<n,
\end{equation}
and $\operatorname{div}H_2=0$, $\Delta H_2=0$.

Let $f_o=(f-\chi_o)\circ\Xi_o$. If $o$ is a critical point of $u$, set $\epsilon=e^{-f_o(0)}=u(o)^{-\frac{4}{n-4}}$ and
\begin{equation*}
g_\epsilon(y)=g_o(\epsilon y)\quad\text{and}\quad F(y)=f_o(\epsilon y)+\log\epsilon.
\end{equation*}
Then $F(0)=0$, $\nabla F(0)=0$ and, for every fixed $S>0$ and integer $k\geq0$,
\begin{equation*}
\left\|\log g_\epsilon-\sum_{j=2}^J\epsilon^jH_j\right\|_{C^k(B_{2S})}\leq C_{S,J,k}\epsilon^{J+1}
\end{equation*}
if $\epsilon$ is sufficiently small.
\end{lemma}
\begin{proof}
By Lee-Parker~\cite[Theorems 5.1 and 5.2]{LP}, we can choose $g_o$ with $\operatorname{Ric}_{g_o}(o)=0$, $dR_{g_o}(o)=0$ and $|\log\det g_o(x)|\leq C_g|x|^n$. In a local orthonormal frame, each homogeneous term of $\chi_o$ of degree at least two is obtained by inverting a fixed linear map on homogeneous polynomials with right-hand side depending smoothly on $o$. Taking the constant and linear terms to be zero and using a fixed radial cutoff gives the smooth dependence on $o$. The uniform estimates follow by compactness.

By Gauss's lemma, $g_o(x)x=x$. Comparing homogeneous terms in
\begin{equation*}
(\log g_o(x))x=0\quad\text{and}\quad\operatorname{tr}\log g_o(x)=\log\det g_o(x)=O(|x|^n)
\end{equation*}
gives \eqref{eq:normal-tensors}. Since $\operatorname{Ric}_{g_o}(o)=0$ and
\begin{equation*}
(g_o)_{ij}(x)=\delta_{ij}-\frac{1}{3}\sum_{k,l=1}^n(\operatorname{Rm}_{g_o})_{ikjl}(o)x^kx^l+O(|x|^3),
\end{equation*}
we have $\operatorname{div}H_2=0$ and $\Delta H_2=0$.

Since $\chi_o(o)=0$ and $d\chi_o(o)=0$, we have $f_o(0)=f(o)$ and $df_o(0)=df(o)$. Thus $F(0)=0$ and $\nabla F(0)=0$ if $du(o)=0$.

For $|\alpha|\leq J$, we apply Taylor's formula to $\partial^\alpha\log g_o$ at the origin and set $x=\epsilon y$. Since $\partial_y^\alpha\log g_\epsilon(y)=\epsilon^{|\alpha|}(\partial^\alpha\log g_o)(\epsilon y)$, the derivatives of order greater than $J$ are $O(\epsilon^{J+1})$ on $B_{2S}$. This proves the estimate for $\log g_\epsilon$ in $C^k(B_{2S})$.
\end{proof}

Since $g_o$ and $g$ agree to first order at $o$, for every fixed $R>0$ and integer $k\geq0$ we have
\begin{equation}\label{eq:normal-rescaling-error}
\|\epsilon^{-1}(\exp_o^g)^{-1}\bigl(\Xi_o(\epsilon\,\cdot)\bigr)-\operatorname{id}\|_{C^k(B_R)}+\|g_o(\epsilon\,\cdot)-I\|_{C^k(B_R)}+\|(\chi_o\circ\Xi_o)(\epsilon\,\cdot)\|_{C^k(B_R)}\leq C_{R,k}\epsilon^2.
\end{equation}
In particular, $d_g(o,\Xi_o(x))=|x|+O(|x|^3)$. For $r_g$ sufficiently small,
\begin{equation*}
\frac{|x|}{2}\leq d_g(o,\Xi_o(x))\leq 2|x|\quad\text{for all }x\in B_{r_g}.
\end{equation*}

In the Taylor expansion of $\log g_o$, we retain the terms of degree $j\geq2$ with $2j\leq n-4$. Let
\begin{equation}\label{eq:threshold}
J=\begin{cases}
1,&5\leq n\leq7,\\
\left\lfloor\frac{n-4}{2}\right\rfloor,&8\leq n\leq26,
\end{cases}
\quad\text{so that}\quad J+1>\frac{n-4}{2}.
\end{equation}
For $5\leq n\leq7$, the sum $\sum_{j=2}^J H_j$ is empty. If $n\geq8$ is even, then $2J=n-4$.

\subsection{Reduction to a bubbling sequence}
We now return to the strictly admissible metric $g$.

\begin{lemma}\label{lem:height-reduction}
For each $C>0$, the set of positive solutions $u$ of \eqref{eq:main} satisfying $\max_Mu\leq C$ is compact in $C^\infty(M)$. For every integer $k\geq0$, the $C^k(M,g)$ norms of $u$ and $u^{-1}$ are bounded uniformly in terms of $k$, $M$, $g$ and $C$.
\end{lemma}
\begin{proof}
Let $u(x_0)=\max_M u$. As in the proof of Lemma~\ref{lem:automatic-admissibility}, we have $A_{g_u}(x_0)\geq A_g(x_0)$. By \eqref{eq:f-equation} and the monotonicity of $\sigma_2$ on $\Gamma_2^+$, we obtain
\begin{equation*}
\frac{n(n-1)}{8}(\max_Mu)^{\frac{16}{n-4}}=\sigma_2(g^{-1}A_{g_u})(x_0)\geq\min_M\sigma_2(g^{-1}A_g)>0.
\end{equation*}
Applying \eqref{eq:local-log} to $f$ on a finite cover of $M$, we have $\|\nabla_g\log u\|_{L^\infty(M)}\leq C_1(M,g,C)$. Hence
\begin{equation*}
\min_Mu\geq(\max_Mu)e^{-C_1\operatorname{diam}_g(M)}\geq c(M,g,C)>0.
\end{equation*}
The estimates now follow from Lemma~\ref{lem:basic-local} and $u=e^{\frac{n-4}{4}f}$. Every sequence of such solutions has a subsequence converging in $C^\infty(M)$ to a positive solution of \eqref{eq:main}.
\end{proof}

If the upper bound fails, we rescale at a maximum point. Set
\begin{equation}\label{eq:bubble}
F_*(y)=-\log\left(1+\frac{|y|^2}{4}\right).
\end{equation}

\begin{lemma}\label{lem:first-bubble}
Let $u_i$ be a sequence of positive solutions of \eqref{eq:main} with $u_i(z_i)=\max_M u_i\to\infty$. Set $f_i=\frac{4}{n-4}\log u_i$, $\epsilon_i=u_i(z_i)^{-\frac{4}{n-4}}=e^{-f_i(z_i)}$ and $F_i(y)=f_{i,z_i}(\epsilon_i y)+\log\epsilon_i$. Then
\begin{equation*}
(f_i\circ\exp_{z_i}^g)(\epsilon_i\,\cdot)+\log\epsilon_i\longrightarrow F_*\quad\text{and}\quad F_i\longrightarrow F_*\quad\text{in }C^\infty_{\mathrm{loc}}(\mathbb{R}^n).
\end{equation*}
\end{lemma}
\begin{proof}
Fix $R>0$. Since $f_i\leq f_i(z_i)$ on $M$, it follows from \eqref{eq:normal-rescaling-error} that for all sufficiently large $i$,
\begin{equation*}
F_i(y)\leq-\chi_{z_i}(\Xi_{z_i}(\epsilon_i y))\leq C_R\epsilon_i^2\quad\text{for all }y\in B_{4R}.
\end{equation*}
Applying \eqref{eq:local-log} on a finite cover of $B_{2R}$ and using $F_i(0)=0$, we obtain
\begin{equation*}
\|F_i\|_{C^2(B_{2R})}\leq C_R.
\end{equation*}

Since $g_{z_i}(\epsilon_i\,\cdot)\to I$ in $C^\infty_{\mathrm{loc}}(\mathbb{R}^n)$, it follows from Lemma~\ref{lem:basic-local} that a subsequence of $F_i$ converges in $C^\infty_{\mathrm{loc}}(\mathbb{R}^n)$ to an admissible solution $F$ of
\begin{equation*}
\sigma_2\left(-\nabla^2F+dF\otimes dF-\frac{1}{2}|\nabla F|^2I\right)=\frac{n(n-1)}{8}e^{4F}\quad\text{in }\mathbb{R}^n.
\end{equation*}

Since $F(0)=0$ and $\nabla F(0)=0$, applying Li-Li~\cite[Theorem 1.3 and Remark 1.8]{LL} to $e^{\frac{n-2}{2}F}$ gives $F=F_*$. Thus the whole sequence converges. Using \eqref{eq:normal-rescaling-error}, we obtain the same limit in the normal coordinates of $g$.
\end{proof}

\subsection{Spherical means}
In the conformal normal coordinates of Lemma~\ref{lem:normal-coords} we write $g$ and $f$ for $g_o$ and $f_o$, respectively. Let $x=r\theta$ with $\theta\in\mathbb{S}^{n-1}$. If $d\theta$ is the round area measure on $\mathbb{S}^{n-1}$, then
\begin{equation*}
g=dr^2+r^2\gamma(r),\quad dv_g=r^{n-1}j(r,\theta)\,dr\,d\theta,
\end{equation*}
where
\begin{equation*}
j(r,\theta)=\frac{dv_{\gamma(r)}}{d\theta}(\theta)=\sqrt{\det g(r\theta)}.
\end{equation*}
Here $\det g$ is taken in the coordinates $x$ and $\log j=O(r^n)$. Let $d\mu=\frac{d\theta}{|\mathbb{S}^{n-1}|}$ and write
\begin{equation*}
\langle h\rangle(r)=\int_{\mathbb{S}^{n-1}}h(r,\theta)\,d\mu(\theta).
\end{equation*}

Let $t=\log r$. To estimate $\langle f\rangle$, we first consider the radial metric
\begin{equation*}
e^{2\langle f\rangle}g_{\mathrm{euc}}=(re^{\langle f\rangle})^2(dt^2+\sigma),
\end{equation*}
where $g_{\mathrm{euc}}$ is the Euclidean metric on $\mathbb{R}^n$ and $\sigma$ is the round metric on $\mathbb{S}^{n-1}$.

We set
\begin{equation}\label{eq:radial-variables}
\varrho=re^{\langle f\rangle},\qquad p=-\partial_t\log\varrho=-1-\partial_t\langle f\rangle,\qquad \beta=\frac{1-p^2}{2}.
\end{equation}
By \eqref{eq:conformal}, in a Euclidean orthonormal frame with first vector $\partial_r$, we have
\begin{equation}\label{eq:radial-eigenvalues}
r^2 A_{e^{2\langle f\rangle}g_{\mathrm{euc}}}=\operatorname{diag}(p_t-\beta,\beta,\dots,\beta).
\end{equation}
Thus $\beta$ is the tangential eigenvalue of the rescaled Schouten tensor.

If $\langle f\rangle$ is a radial solution of \eqref{eq:f-equation} with $g_{ij}=\delta_{ij}$, then
\begin{equation*}
\beta p_t+\frac{n-4}{2}\beta^2=\frac{n}{8}\varrho^4.
\end{equation*}
Since $\varrho_t=-p\varrho$ and $\beta_t=-pp_t$, we obtain
\begin{equation*}
\frac{d}{dt}\left[\varrho^{n-4}(4\beta^2-\varrho^4)\right]=-8p\varrho^{n-4}\left(\beta p_t+\frac{n-4}{2}\beta^2-\frac{n}{8}\varrho^4\right)=0.
\end{equation*}

\section{The Pohozaev identity and the linearized bubble}\label{sec:linear-bubble}

We next derive the corresponding Pohozaev identity for nonradial functions. Let $s=|y|$ and $t=\log s$. For a metric $\gamma$, write $\sigma_2^\gamma(A)=\sigma_2(\gamma^{-1}A)$ and set
\begin{equation}\label{eq:positive-target-equation}
\mathcal{G}_\gamma(F)=\sigma_2^\gamma\left(A_\gamma-\nabla_\gamma^2F+dF\otimes dF-\frac{1}{2}|dF|_\gamma^2\gamma\right)-\frac{n(n-1)}{8}e^{4F}.
\end{equation}
Let $g_\epsilon$ and $F$ be as in Lemma~\ref{lem:normal-coords}. By \eqref{eq:f-equation} and \eqref{eq:conformal}, $\mathcal{G}_{g_\epsilon}(F)=0$.

\subsection{Pohozaev identity and boundary expansion}

Let $g=e^{2F}g_{\mathrm{euc}}$ and $p_F=-1-sF_s$. On the cylinder we write $g=(se^F)^2(dt^2+\sigma)$. By \eqref{eq:conformal}, the restriction of $A_g$ to the sphere is
\begin{equation*}
A_g|_{T\mathbb{S}^{n-1}}=\frac{1-p_F^2-|\nabla_{\mathbb{S}}F|^2}{2}\sigma-\nabla_{\mathbb{S}}^2F+d_{\mathbb{S}}F\otimes d_{\mathbb{S}}F.
\end{equation*}
Set
\begin{equation}\label{eq:ac-full-sphere-flux}
\mathcal{P}(F,s)=\frac{8}{(n-1)(n-2)}
\left\langle(se^F)^{n-4}\sigma_2^\sigma\bigl(A_g|_{T\mathbb{S}^{n-1}}\bigr)\right\rangle-\left\langle(se^F)^n\right\rangle.
\end{equation}

\begin{lemma}\label{lem:ac-flat-current}
Let $F$ be smooth on $\overline{B_S}$. For $0<s\leq S$, we have
\begin{equation}\label{eq:ac-source-offshell}
\begin{aligned}
\mathcal{P}(F,s)&=-\frac{8}{(n-1)|\mathbb{S}^{n-1}|}\int_{B_s}p_Fe^{(n-4)F}\mathcal{G}_{\mathrm{euc}}(F)\,dy,\\
\frac{d}{dt}\mathcal{P}(F,s)&=-\frac{8}{n-1}s^n\left\langle p_Fe^{(n-4)F}\mathcal{G}_{\mathrm{euc}}(F)\right\rangle.
\end{aligned}
\end{equation}
In particular, $\lim_{s\downarrow0}\mathcal{P}(F,s)=0$. The second identity also holds on any annulus where $F$ is smooth. If $F$ is radial, then
\begin{equation}\label{eq:radial-flux}
\mathcal{P}(F,s)=(se^F)^{n-4}\left((1-p_F^2)^2-(se^F)^4\right).
\end{equation}
\end{lemma}
\begin{proof}
Let $X=y\cdot\nabla$. Then $\mathcal{L}_Xg=-2p_Fg$. The second Newton tensor of $A_g$ is
\begin{equation*}
T_2=\sigma_2^g(A_g)I-J_g g^{-1}A_g+(g^{-1}A_g)^2.
\end{equation*}
By $\operatorname{div}_g A_g=dJ_g$ and $\sigma_2^g(A_g)=\frac{1}{2}(J_g^2-|A_g|_g^2)$, we have
\begin{equation*}
(\operatorname{div}_gT_2)_j=\sum_{i,k=1}^n A_g^{ik}\bigl((\nabla^g_i A_g)_{kj}-(\nabla^g_j A_g)_{ki}\bigr)=0,
\end{equation*}
where the last equality follows from the Codazzi identity for the conformally flat metric $g$. Using $\operatorname{tr}T_2=(n-2)\sigma_2^g(A_g)$, we obtain
\begin{equation}\label{eq:density-variation}
\operatorname{div}_g\left(\frac{T_2X}{n-2}-\frac{n-1}{8}X\right)
=-p_F\left(\sigma_2^g(A_g)-\frac{n(n-1)}{8}\right)
=-p_Fe^{-4F}\mathcal{G}_{\mathrm{euc}}(F).
\end{equation}

In a $g$-orthonormal frame with first vector $\nu_g=(se^F)^{-1}X$, the first diagonal entry of $T_2$ is the sum of the principal minors of order two of the tangential block of $A_g$. Thus
\begin{equation*}
g(T_2\nu_g,\nu_g)=(se^F)^{-4}\sigma_2^\sigma\bigl(A_g|_{T\mathbb{S}^{n-1}}\bigr).
\end{equation*}
Integrating \eqref{eq:density-variation} over $B_s$ and using $dS_g=(se^F)^{n-1}d\theta$, we obtain the first identity in \eqref{eq:ac-source-offshell}. Integrating over an annulus and differentiating in $t$ gives the second identity. If $F$ is radial, then $A_g|_{T\mathbb{S}^{n-1}}=\frac{1-p_F^2}{2}\sigma$, which gives \eqref{eq:radial-flux}.
\end{proof}

Define $\varrho$, $p$ and $\beta$ by \eqref{eq:radial-variables} with $f=F$ and $r=s$. By \eqref{eq:radial-flux},
\begin{equation*}
\mathcal{P}(\langle F\rangle,s)=\varrho^{n-4}(4\beta^2-\varrho^4).
\end{equation*}

Let $v=F-\langle F\rangle$ and $h=v_t$. Since $\langle v\rangle=\langle h\rangle=0$, the first variation of $\mathcal{P}(\langle F\rangle+\tau v,s)$ at $\tau=0$ vanishes. Set
\begin{equation*}
Q_{p,\varrho}(v,h)=\frac{1}{2\varrho^{n-4}}\left.\frac{d^2}{d\tau^2}\right|_{\tau=0}\mathcal{P}(\langle F\rangle+\tau v,s).
\end{equation*}

\begin{lemma}\label{lem:pohozaev-boundary}
All the norms below are taken on $\mathbb{S}^{n-1}$. We have
\begin{equation}\label{eq:ac-boundary-quadratic}
\begin{aligned}
Q_{p,\varrho}(v,h)={}&(6p^2-2)\langle h^2\rangle+8(n-4)p\beta\langle vh\rangle+\frac{1}{2}\left(4(n-4)^2\beta^2-n^2\varrho^4\right)\langle v^2\rangle\\
&+\frac{4(1+(n-5)\beta)}{n-1}\langle|\nabla_{\mathbb{S}}v|^2\rangle+\frac{8p}{n-1}\langle \nabla_{\mathbb{S}}v\cdot \nabla_{\mathbb{S}}h\rangle.
\end{aligned}
\end{equation}
If $|p|+\varrho\leq C_0$ and $\|v\|_{C^2}+\|h\|_{C^0}\leq C_0\tau$ for some $0<\tau\leq1$, then
\begin{equation}\label{eq:ac-boundary-Taylor}
\left|\frac{\mathcal{P}(F,s)-\mathcal{P}(\langle F\rangle,s)}{\varrho^{n-4}}-Q_{p,\varrho}(v,h)\right| \leq C\tau\left(\|v\|_{H^1}^2+\|h\|_{L^2}^2\right),
\end{equation}
where $C$ depends only on $n$ and $C_0$.
\end{lemma}
\begin{proof}
We omit the subscript $\mathbb{S}$ on the angular derivatives. Since $p_F=p-h$, we have
\begin{equation*}
A_g|_{T\mathbb S^{n-1}}=\frac{1-p_F^2}{2}\sigma-\nabla^2v+dv\otimes dv-\frac{1}{2}|\nabla v|^2\sigma.
\end{equation*}
Using $\sigma_2(aI+D)=\frac{(n-1)(n-2)}{2}a^2+(n-2)a\operatorname{tr}D+\sigma_2(D)$ on the sphere, we obtain
\begin{equation*}
\begin{aligned}
&\frac{8}{(n-1)(n-2)}\sigma_2^\sigma\bigl(A_g|_{T\mathbb{S}^{n-1}}\bigr)\\
= &(1-p_F^2)^2-\frac{4(1-p_F^2)}{n-1}\Delta v-\frac{4(n-3)\beta}{n-1}|\nabla v|^2
+\frac{8\sigma_2^\sigma(\nabla^2v)}{(n-1)(n-2)}+O(\tau|\nabla v|^2).
\end{aligned}
\end{equation*}
Here we used $1-p_F^2=2\beta+O(\tau)$ and $|\nabla^2v|+|\nabla v|\leq C\tau$. For the term quadratic in $\nabla^2v$, the Ricci identity gives
\begin{equation}\label{eq:ac-boundary-exact}
2\sigma_2^\sigma(\nabla^2v)=\operatorname{div}\left((\Delta v)\nabla v-\nabla^2v\,\nabla v\right)+(n-2)|\nabla v|^2.
\end{equation}
Multiplying \eqref{eq:ac-boundary-exact} by $e^{(n-4)v}$ and integrating by parts, we obtain
\begin{equation*}
2\left\langle e^{(n-4)v}\sigma_2^\sigma(\nabla^2v)\right\rangle
=(n-2)\langle|\nabla v|^2\rangle+O\left(\tau\langle|\nabla v|^2\rangle\right)
\end{equation*}
since $\|\nabla^2v\|_{L^\infty}\leq C\tau$.

In the term linear in $\Delta v$, we use
\begin{equation*}
e^{(n-4)v}(1-p_F^2)=2\beta+2(n-4)\beta v+2ph+O(v^2+h^2).
\end{equation*}
Since $\langle\Delta v\rangle=0$ and $|\Delta v|\leq C\tau$, we have
\begin{equation*}
\begin{aligned}
\frac{\mathcal{P}(F,s)}{\varrho^{n-4}}
= &\left\langle e^{(n-4)v}(1-p_F^2)^2-\varrho^4e^{nv}\right\rangle
-\frac{8}{n-1}\left\langle\bigl((n-4)\beta v+ph\bigr)\Delta v\right\rangle\\
&+\frac{4(1-(n-3)\beta)}{n-1}\langle|\nabla v|^2\rangle
+O\left(\tau\langle v^2+h^2+|\nabla v|^2\rangle\right).
\end{aligned}
\end{equation*}
Since $(1-p_F^2)^2=4\beta^2+8p\beta h+(6p^2-2)h^2+O(|h|^3)$ and $\langle v\rangle=\langle h\rangle=0$, expanding the exponentials in the first term and integrating by parts in the second give \eqref{eq:ac-boundary-quadratic} and \eqref{eq:ac-boundary-Taylor}. The last term in \eqref{eq:ac-boundary-quadratic} pairs $\nabla v\in H^{\frac{1}{2}}$ with $\nabla h\in H^{-\frac{1}{2}}$. Thus $Q_{p,\varrho}$ extends continuously to $H^{\frac{3}{2}}\times H^{\frac{1}{2}}$.
\end{proof}

\subsection{The linearized operator}

To estimate $Q_{p,\varrho}(v,h)$, we first relate the normal derivative of a solution of the linearized equation to its boundary values. By \eqref{eq:bubble},
\begin{equation*}
\nabla F_*=-\frac{2y}{|y|^2+4}\quad\text{and}\quad -\nabla^2F_*+dF_*\otimes dF_*-\frac{1}{2}|\nabla F_*|^2I=\frac{8}{(|y|^2+4)^2}I.
\end{equation*}
Since $D\sigma_2(aI)[B]=(n-1)a\operatorname{tr}B$, we obtain
\begin{equation}\label{eq:jacobi}
D_F\mathcal{G}_{\mathrm{euc}}(F_*)[\varphi]=-\frac{8(n-1)}{(|y|^2+4)^2}L_*\varphi,
\end{equation}
where
\begin{equation*}
\begin{aligned}
L_*\varphi&=\Delta\varphi-\frac{2(n-2)y\cdot \nabla \varphi}{|y|^2+4}+\frac{16n}{(|y|^2+4)^2}\varphi\\
&=(|y|^2+4)^{n-2}\operatorname{div}\left((|y|^2+4)^{-(n-2)}\nabla \varphi\right)+\frac{16n}{(|y|^2+4)^2}\varphi.
\end{aligned}
\end{equation*}
Thus $L_*$ with zero Dirichlet boundary data is self-adjoint in $L^2(B_S,(|y|^2+4)^{-(n-2)}dy)$.

Choose an orthonormal basis $\{Y_{\ell m}\}$ of spherical harmonics in $L^2(\mathbb{S}^{n-1},\mu)$ such that $-\Delta_{\mathbb{S}}Y_{\ell m}=\lambda_\ell Y_{\ell m}$, where $\lambda_\ell=\ell(\ell+n-2)$. Write
\begin{equation*}
\varphi(s,\theta)=\sum_{\ell=0}^\infty\sum_m \varphi_{\ell m}(s)Y_{\ell m}(\theta),\quad \varphi_{\ell m}(s)=\langle \varphi(s,\cdot)Y_{\ell m}\rangle.
\end{equation*}
If $L_*\varphi=0$, then each $\varphi_{\ell m}$ satisfies
\begin{equation}\label{eq:jacobi-radial}
\psi''+\left(\frac{n-1}{s}-\frac{2(n-2)s}{s^2+4}\right)\psi' -\left(\frac{\lambda_\ell}{s^2}-\frac{16n}{(s^2+4)^2}\right)\psi=0.
\end{equation}
The indicial roots at $s=0$ are $\ell$ and $-\ell-n+2$. Let $\psi_\ell$ be the solution of \eqref{eq:jacobi-radial} satisfying $\lim_{s\downarrow0}\frac{\psi_\ell(s)}{s^\ell}=1$. Near $s=0$, we have $\psi_\ell=s^\ell(1+O(s^2))$ and $(\psi_\ell)_t=s^\ell(\ell+O(s^2))$.

Differentiating $F_*(\lambda y)+\log\lambda$ and $F_*(y+a)$ with respect to $\lambda$ and $a$ at $\lambda=1$ and $a=0$, respectively, we obtain after normalization
\begin{equation*}
\psi_0(s)=\frac{4-s^2}{4+s^2}\quad\text{and}\quad\psi_1(s)=\frac{4s}{s^2+4}.
\end{equation*}

For $\ell\geq2$, we claim that
\begin{equation*}
(\ell-1)\psi_\ell<(\psi_\ell)_t<(\ell+n-2)\psi_\ell\quad\text{for all }s>0.
\end{equation*}
Both inequalities hold for small $s>0$. At the first point where $(\psi_\ell)_t=a\psi_\ell$ with $a=\ell-1$ or $a=\ell+n-2$, we have $\psi_\ell>0$ and, by \eqref{eq:jacobi-radial},
\begin{equation*}
\partial_t\bigl((\psi_\ell)_t-a\psi_\ell\bigr)
=\left[\lambda_\ell+(n-2)\frac{s^2-4}{s^2+4}a-\frac{16ns^2}{(s^2+4)^2}-a^2\right]\psi_\ell.
\end{equation*}
For $a=\ell-1$, the expression in brackets is at least $2\ell-3>0$. For $a=\ell+n-2$, it is negative. Both contradict the choice of the first point.

It follows that $\psi_\ell(S)\neq0$ for all $\ell\geq0$ and $S\geq4$. If $Y_\ell$ is a spherical harmonic of degree $\ell$, then
\begin{equation*}
\varphi(s,\theta)=\frac{\psi_\ell(s)}{\psi_\ell(S)}Y_\ell(\theta)
\end{equation*}
satisfies $L_*\varphi=0$ in $B_S$ and
\begin{equation*}
\varphi(S,\theta)=Y_\ell(\theta)\quad\text{and}\quad S\partial_s\varphi(S,\theta)=d_\ell Y_\ell(\theta),\quad d_\ell=\frac{S\psi_\ell'(S)}{\psi_\ell(S)}.
\end{equation*}

Write
\begin{equation*}
p_*(s)=-1-sF_*'(s)=\frac{s^2-4}{s^2+4}\quad\text{and}\quad \varrho_*(s)=se^{F_*(s)}=\frac{4s}{s^2+4}.
\end{equation*}
In the boundary integrals we write $p_*=p_*(S)$ and $\varrho_*=\varrho_*(S)$. For $\ell\geq1$ and $\langle Y_\ell^2\rangle=1$, set
\begin{equation*}
a_\ell=Q_{p_*,\varrho_*}(Y_\ell,d_\ell Y_\ell).
\end{equation*}
By \eqref{eq:ac-boundary-quadratic}, $a_\ell$ is independent of the choice of $Y_\ell$.

\begin{lemma}\label{lem:ac-DN}
Let $S\geq4$. For every $h\in L^2(B_S)$ and $\xi\in H^{\frac{3}{2}}(\partial B_S)$, there exists a unique $\varphi\in H^2(B_S)$ satisfying
\begin{equation*}
\begin{cases}
L_*\varphi=h&\text{in }B_S,\\
\varphi=\xi&\text{on }\partial B_S.
\end{cases}
\end{equation*}
Moreover,
\begin{equation}\label{eq:ac-Dirichlet-estimate}
\|\varphi\|_{H^2(B_S)}+S\|\partial_s\varphi\|_{H^{\frac{1}{2}}(\partial B_S)} \leq C_S\left(\|h\|_{L^2(B_S)}+\|\xi\|_{H^{\frac{3}{2}}(\partial B_S)}\right).
\end{equation}

For every $\ell\geq2$, we have
\begin{equation}\label{eq:dtN-bounds}
\ell-1\leq d_\ell\leq\ell+n-2
\end{equation}
and
\begin{equation}\label{eq:ac-DN-positive}
a_\ell\geq\frac{12}{5(n-1)}\sqrt{\frac{2}{n}}\lambda_\ell^{\frac{3}{2}}.
\end{equation}
For $\ell=1$, we have $a_1=-2(1-p_*^2)(n-1-p_*^2)<0$.
\end{lemma}
\begin{proof}
If $L_*\varphi=0$ and $\varphi\in H^2(B_S)\cap H_0^1(B_S)$, then $\varphi$ is smooth at the origin by elliptic regularity. Thus $\varphi_{\ell m}=c_{\ell m}\psi_\ell$ and $c_{\ell m}\psi_\ell(S)=0$. Since $\psi_\ell(S)\neq0$ for all $\ell$, we have $\varphi=0$. Existence, uniqueness and the $H^2$ estimate follow from the Fredholm alternative and boundary regularity~\cite[Theorems 4.10 and 4.18(i)]{McLean}. By \cite[Theorem 3.37]{McLean},
\begin{equation*}
\|\partial_s\varphi\|_{H^{\frac{1}{2}}(\partial B_S)}\leq C_S\|\nabla \varphi\|_{H^1(B_S)}\leq C_S\|\varphi\|_{H^2(B_S)}.
\end{equation*}
This proves \eqref{eq:ac-Dirichlet-estimate}.

The bounds in \eqref{eq:dtN-bounds} follow from the inequalities for $(\psi_\ell)_t$ proved above. By \eqref{eq:ac-boundary-quadratic} and $\varrho_*^2=1-p_*^2$, we have
\begin{equation*}
\begin{aligned}
a_\ell={}&(6p_*^2-2)d_\ell^2+\left(4(n-4)p_*(1-p_*^2)+\frac{8p_*\lambda_\ell}{n-1}\right)d_\ell\\
&-4(n-2)(1-p_*^2)^2+\frac{4+2(n-5)(1-p_*^2)}{n-1}\lambda_\ell.
\end{aligned}
\end{equation*}

For $\ell\geq2$, since $\frac{3}{5}\leq p_*<1$ and $2n\leq\lambda_\ell\leq\frac{n}{2}\ell^2$, we have
\begin{equation*}
\frac{4+2(n-5)(1-p_*^2)}{n-1}\lambda_\ell-4(n-2)(1-p_*^2)^2\geq8-12(1-p_*^2)^2>0.
\end{equation*}
Hence by \eqref{eq:dtN-bounds},
\begin{equation*}
a_\ell\geq\frac{8p_*\lambda_\ell}{n-1}d_\ell\geq\frac{12\lambda_\ell\ell}{5(n-1)}\geq\frac{12}{5(n-1)}\sqrt{\frac{2}{n}}\lambda_\ell^{\frac{3}{2}}.
\end{equation*}

Substituting $d_1=-p_*$ and $\lambda_1=n-1$ gives the formula for $a_1$.
\end{proof}

\subsection{Metric and conformal variations at the standard bubble}

We next estimate the contribution of the background metric to \eqref{eq:ac-source-offshell}. For a smooth symmetric $(0,2)$-tensor $h$ on $\overline{B_S}$, define
\begin{equation*}
\mathcal{E}_1(h,F)=\left.\frac{d}{d\tau}\right|_{\tau=0}\mathcal{G}_{\exp(\tau h)}(F).
\end{equation*}
Since $p_*e^{(n-4)F_*}$ is radial, we first determine when $\langle\mathcal{E}_1(h,F_*)\rangle=0$.

\begin{lemma}\label{lem:ac-normal-linear-projection}
If $h(y)y=0$, then
\begin{equation}\label{eq:first-metric}
\mathcal{E}_1(h,F_*)=\frac{4}{(s^2+4)^2}\left(\operatorname{div}\operatorname{div}h-\Delta\vartheta\right) -\frac{4(n-1)F_*'(s)}{(s^2+4)^2}\vartheta_s,
\end{equation}
where $\vartheta=\operatorname{tr}h$.

For every smooth radial function $\rho$, we have
\begin{equation}\label{eq:ac-normal-boundary-projection}
\int_{B_S}\rho(s)\operatorname{div}\operatorname{div}h\,dy =-\frac{\rho(S)}{S}\int_{\partial B_S}\vartheta\,dS +\int_{B_S}\frac{\rho'(s)}{s}\vartheta\,dy.
\end{equation}
In particular, if $\vartheta=0$, then
\begin{equation*}
\int_{B_S}\rho(s)\mathcal{E}_1(h,F_*)\,dy=0.
\end{equation*}
\end{lemma}
\begin{proof}
Let $\gamma=\exp(\tau h)$. Since $\gamma(y)y=y$, by \eqref{eq:conformal} we have
\begin{equation*}
A_{e^{2F_*}\gamma}=\frac{8}{(s^2+4)^2}\gamma+A_\gamma-\frac{F_*'(s)}{s}\left(\nabla_\gamma^2\frac{s^2}{2}-\gamma\right).
\end{equation*}
By a direct calculation,
\begin{equation*}
\left.\frac{d}{d\tau}\right|_{\tau=0}\left(\nabla_\gamma^2\frac{s^2}{2}-\gamma\right)=\frac{s}{2}\partial_s h
\end{equation*}
and
\begin{equation*}
\left.\frac{d}{d\tau}\right|_{\tau=0}\operatorname{tr}_\gamma A_\gamma =\frac{1}{2(n-1)}\left.\frac{d}{d\tau}\right|_{\tau=0}R_\gamma =\frac{\operatorname{div}\operatorname{div}h-\Delta\vartheta}{2(n-1)}.
\end{equation*}
Differentiating $\sigma_2(\gamma^{-1}A_{e^{2F_*}\gamma})$ at $\tau=0$ gives \eqref{eq:first-metric}.

Since $0=\operatorname{div}(h(y)y)=(\operatorname{div}h)\cdot y+\vartheta$, integration by parts gives \eqref{eq:ac-normal-boundary-projection}. If $\vartheta=0$, the last assertion follows from \eqref{eq:first-metric} and \eqref{eq:ac-normal-boundary-projection} with $\rho(s)$ replaced by $\frac{4\rho(s)}{(s^2+4)^2}$.
\end{proof}

To compute the mixed term in the Pohozaev identity, we differentiate the product of $p_Fe^{(n-4)F}$ and $\mathcal{E}_1(H,F)$. For a smooth symmetric tensor $H$ and a smooth function $w$ on $\overline{B_S}$, set
\begin{equation*}
\mathcal{J}_S(H,w)=\frac{8}{(n-1)|\mathbb{S}^{n-1}|}\left.\frac{d}{d\tau}\right|_{\tau=0}
\int_{B_S}p_{F_*+\tau w}e^{(n-4)(F_*+\tau w)}\mathcal{E}_1(H,F_*+\tau w)\,dy.
\end{equation*}
If $H$ is homogeneous and trace-free with $H(y)y=0$, only the spherical harmonics occurring in $\operatorname{div}\operatorname{div}H$ contribute to $\mathcal{J}_S(H,w)$.

\begin{lemma}\label{lem:scalar-mixed}\label{lem:ac-nonscalar-cancel}
Let $H$ be a symmetric homogeneous tensor of degree $j\geq2$ with $H(y)y=0$ and $\operatorname{tr}H=0$. For $w\in C^\infty(\overline{B_S})$, let
\begin{equation*}
b(s)=\left\langle(\operatorname{div}\operatorname{div}H)(\theta)w(s,\theta)\right\rangle.
\end{equation*}
Then
\begin{equation}\label{eq:ac-general-scalar-mixed}
s^ne^{(n-4)F_*}\left\langle D_F\mathcal{E}_1(H,F_*)[w]\right\rangle
=-\frac{1}{2(n-2)}\frac{d}{dt}\left[s^j\varrho_*^{n-4}(b_t+jb)\right]
\end{equation}
and
\begin{equation}\label{eq:ac-general-Green}
\begin{aligned}
\mathcal{J}_S(H,w)
= &-\frac{4S^j\varrho_*(S)^{n-4}}{(n-1)(n-2)}
\left[p_*b_t+\left(jp_*+\frac{n-4}{2}(1-p_*^2)\right)b\right]_{s=S}\\
&+\frac{32j\,4^{n-4}}{n-1}\int_0^S\frac{s^{n+j-3}b(s)}{(s^2+4)^{n-2}}\,ds.
\end{aligned}
\end{equation}
In particular, if $\operatorname{div}\operatorname{div}H=0$, then
\begin{equation}\label{eq:ac-nonscalar-projection}
\mathcal{E}_1(H,F_*)=0,\quad\left\langle D_F\mathcal{E}_1(H,F_*)[w]\right\rangle=0
\quad\text{and}\quad\mathcal{J}_S(H,w)=0.
\end{equation}
\end{lemma}
\begin{proof}
We compute the spherical mean by testing against radial functions. Let $\gamma=\exp(\tau H)$ and $g=e^{2F_*}\gamma$. By \eqref{eq:conformal},
\begin{equation*}
e^{(n-4)F_*}D_F\mathcal{G}_\gamma(F_*)[w]
=-e^{nF_*}\left(\langle J_g g-A_g,\nabla_g^2w\rangle_g+\frac{n(n-1)}{2}w\right).
\end{equation*}
Since $\operatorname{div}_g(J_g g-A_g)=0$ and $dv_g=e^{nF_*}dy$, this operator is formally self-adjoint with respect to $dy$. Differentiating in $\tau$ at $0$, we see that the same holds for $e^{(n-4)F_*}D_F\mathcal{E}_1(H,F_*)$.

For a radial function $F$, let $p=-1-F_t$ and $\beta=\frac{1-p^2}{2}$. Since $\gamma(y)y=y$ and $\det\gamma=1$, we have $|ds|_\gamma=1$ and $\Delta_\gamma s=\frac{n-1}{s}$. By the Bochner formula,
\begin{equation*}
\operatorname{Ric}_\gamma(\partial_s,\partial_s)
=\frac{n-1}{s^2}-|\nabla_\gamma^2s|_\gamma^2
=-\left|\nabla_\gamma^2s-\frac{\gamma-ds\otimes ds}{s}\right|_\gamma^2=O(\tau^2).
\end{equation*}
Since $F$ is radial, the trace and radial entry of the conformal terms in \eqref{eq:conformal} are independent of $\tau$. Hence by $DR_{\mathrm{euc}}[H]=\operatorname{div}\operatorname{div}H$, the trace and radial entry of the variation of $\gamma^{-1}A_{e^{2F}\gamma}$ are
\begin{equation*}
\frac{\operatorname{div}\operatorname{div}H}{2(n-1)}\quad\text{and}\quad
-\frac{\operatorname{div}\operatorname{div}H}{2(n-1)(n-2)},
\end{equation*}
respectively. The radial and tangential eigenvalues of the first Newton tensor at $\tau=0$ are $\frac{(n-1)\beta}{s^2}$ and $\frac{p_t+(n-3)\beta}{s^2}$ by \eqref{eq:radial-eigenvalues}. It follows that
\begin{equation}\label{eq:ac-raw-nonscalar-response}
\mathcal{E}_1(H,F)=\frac{p_t+(n-4)\beta}{2(n-2)s^2}\operatorname{div}\operatorname{div}H.
\end{equation}

Since $(\varrho_*^{n-4})_t=-(n-4)p_*\varrho_*^{n-4}$, differentiating \eqref{eq:ac-raw-nonscalar-response} at $F_*$ in the direction $\eta\in C_c^\infty((-\infty,\log S))$ gives
\begin{equation*}
D_F\mathcal{E}_1(H,F_*)[\eta]=-\frac{(\varrho_*^{n-4}\eta_t)_t}{2(n-2)s^2\varrho_*^{n-4}}\operatorname{div}\operatorname{div}H.
\end{equation*}
By self-adjointness and $\langle w\operatorname{div}\operatorname{div}H\rangle=s^{j-2}b$, we obtain
\begin{equation*}
\begin{aligned}
&\int_{-\infty}^{\log S}\eta s^ne^{(n-4)F_*}\left\langle D_F\mathcal{E}_1(H,F_*)[w]\right\rangle\,dt\\
= &-\frac{1}{2(n-2)}\int_{-\infty}^{\log S}s^jb(\varrho_*^{n-4}\eta_t)_t\,dt
=\frac{1}{2(n-2)}\int_{-\infty}^{\log S}s^j\varrho_*^{n-4}(b_t+jb)\eta_t\,dt.
\end{aligned}
\end{equation*}
Integrating by parts once more proves \eqref{eq:ac-general-scalar-mixed}.

By \eqref{eq:first-metric} and $(p_*)_t=1-p_*^2=\frac{16s^2}{(s^2+4)^2}$,
\begin{equation*}
s^ne^{(n-4)F_*}\left\langle\bigl((n-4)p_*w-w_t\bigr)\mathcal{E}_1(H,F_*)\right\rangle
=\frac{1}{4}s^j\varrho_*^{n-4}(p_*)_t\bigl((n-4)p_*b-b_t\bigr).
\end{equation*}
Integrating by parts in \eqref{eq:ac-general-scalar-mixed} and using $(\varrho_*^{n-4}(p_*)_t)_t=-(n-2)p_*\varrho_*^{n-4}(p_*)_t$, we obtain
\begin{equation*}
\begin{aligned}
\frac{n-1}{8}\mathcal{J}_S(H,w)
= &-\left.\frac{s^j\varrho_*^{n-4}p_*}{2(n-2)}(b_t+jb)\right|_{s=S}\\
&+\frac{1}{4(n-2)}\int_{-\infty}^{\log S}s^j\left[2j\varrho_*^{n-4}(p_*)_tb-(n-4)\bigl(\varrho_*^{n-4}(p_*)_tb\bigr)_t\right]\,dt.
\end{aligned}
\end{equation*}
The boundary terms at $s=0$ vanish since $s^j\varrho_*^{n-4}=O(s^{n+j-4})$ and $b,b_t$ are bounded. Integrating the last term by parts gives \eqref{eq:ac-general-Green}. If $\operatorname{div}\operatorname{div}H=0$, then $b=0$ and \eqref{eq:ac-nonscalar-projection} follows.
\end{proof}

\section{The local Pohozaev estimate}\label{sec:general-actual-core}
Let $o$ be a critical point of a positive solution $u$ of \eqref{eq:main} and let $f_o$, $\epsilon$, $g_\epsilon$ and $F$ be as in Lemma~\ref{lem:normal-coords}. Fix $S\geq4$ and set $r=S\epsilon$. We have
\begin{equation*}
Se^{\langle F(S,\cdot)\rangle}=re^{\langle f_o(r,\cdot)\rangle}=\varrho(r)\quad\text{and}\quad S\partial_S\langle F(S,\cdot)\rangle=r\partial_r\langle f_o(r,\cdot)\rangle.
\end{equation*}
By \eqref{eq:radial-flux},
\begin{equation*}
\mathcal{P}(\langle F\rangle,S)=\varrho(r)^{n-4}\left(4\beta(r)^2-\varrho(r)^4\right).
\end{equation*}
We estimate this quantity for large $S$. Let $w=F-F_*$. Since the boundary values of $w$ on $\partial B_S$ are unknown, we first approximate $w$ by a solution of the linearized equation and then maximize the quadratic terms over the boundary values of this solution.

For $J$ as in \eqref{eq:threshold}, let $L=2J+2$ and set
\begin{equation*}
B=\sum_{j=2}^J\epsilon^jH_j,\quad Q_J(r)=\sum_{j=2}^Jr^{2j}\|H_j\|^2
\end{equation*}
with $\|H_j\|^2=\langle|H_j(\theta)|^2\rangle$. We define the norm of $B$ coefficientwise by $\|B\|^2=Q_J(\epsilon)$. It need not coincide with the $L^2$-norm of $B$ on the unit sphere. For $5\leq n\leq7$, both sums are empty.

\subsection{Approximation by the linearized equation}
By \eqref{eq:normal-tensors} and \eqref{eq:first-metric}, we have
\begin{equation*}
\mathcal{E}_1(H_j,F_*)=\frac{4}{(s^2+4)^2}\operatorname{div}\operatorname{div}H_j.
\end{equation*}
Hence by \eqref{eq:jacobi} the linearized equation for $w$ is
\begin{equation}\label{eq:linear-correction}
L_*z=\frac{\operatorname{div}\operatorname{div}B}{2(n-1)}\quad\text{in }B_S.
\end{equation}
The right-hand side is orthogonal on each sphere to the spherical harmonics of degrees zero and one, since
\begin{equation*}
\left\langle(\operatorname{div}\operatorname{div}B)Y_\ell\right\rangle
=\frac{1}{s^2}\left\langle B\cdot\nabla_{\mathbb{S}}^2Y_\ell\right\rangle=0\quad\text{for }\ell=0,1.
\end{equation*}
Thus a solution of \eqref{eq:linear-correction} satisfies $z(0)=0$ and $\nabla z(0)=0$ if and only if its components of degrees zero and one vanish. We keep the remaining components of $w$ on the boundary.

\begin{lemma}\label{lem:metric-defect}\label{lem:ac-weighted-response}
Let $z$ solve \eqref{eq:linear-correction} with boundary values given by the orthogonal projection of $w|_{\partial B_S}$ onto the spherical harmonics of degrees at least two. If $\|w\|_{C^2(B_{2S})}\leq\tau$ and $\tau,\epsilon$ are sufficiently small depending on $S$, then
\begin{equation}\label{eq:ac-weighted-response-estimates}\eqalias{eq:low-H2}\eqalias{eq:ac-shift-control}
\|w\|_{H^2(B_S)}\leq C_S\left(\|z\|_{H^2(B_S)}+\|B\|+\epsilon^{J+1}\right)
\end{equation}
and
\begin{equation}\label{eq:ac-linear-response-error}\eqalias{eq:low-trace-error}\eqalias{eq:low-mode-estimate}
\|w-z\|_{H^2(B_S)}
\leq C_S(\tau+\epsilon^2)\left(\|w\|_{H^2(B_S)}+\|B\|\right)+C_S\epsilon^{J+1}.
\end{equation}
\end{lemma}
\begin{proof}
Let $h=\log g_\epsilon$. By Lemma~\ref{lem:normal-coords}, $\|B\|\leq C\epsilon^2$ and
\begin{equation}\label{eq:ac-weighted-metric}
\|h-B\|_{C^2(B_{2S})}\leq C_S\epsilon^{J+1},\quad
\|\operatorname{tr}h\|_{C^2(B_{2S})}\leq C_S\epsilon^n.
\end{equation}
Since $\mathcal{G}_{g_\epsilon}(F)=0$, expanding $\mathcal{G}_{\exp h}(F_*+w)$ at $(h,w)=(0,0)$ and using \eqref{eq:jacobi} and \eqref{eq:first-metric}, we obtain
\begin{equation}\label{eq:ac-path}
\left|L_*w-\frac{\operatorname{div}\operatorname{div}B}{2(n-1)}\right|
\leq C_S(\tau+\epsilon^2)\left(\sum_{k=0}^2|\nabla^kw|+\|B\|\right)+C_S\epsilon^{J+1}.
\end{equation}
To control the degree-zero and degree-one boundary components of $w-z$ using the normalization at the origin, we first estimate $w$ in $C^2(B_{\frac{3S}{4}})$. Since $\mathcal G_{g_\epsilon}(F)=0$, we have
\begin{equation*}
-\int_0^1D_F\mathcal G_{g_\epsilon}(F_*+\lambda w)[w]\,d\lambda
=\mathcal G_{g_\epsilon}(F_*).
\end{equation*}
By \eqref{eq:jacobi}, the operator on the left is uniformly elliptic if $\|h\|_{C^2}+\|w\|_{C^2}$ is sufficiently small. Since $e^F$ is bounded above and below by positive constants depending on $S$, Lemma~\ref{lem:basic-local} applied on balls of radius one gives $\|F\|_{C^{16}(B_S)}\leq C_S$. Hence the coefficients are bounded in $C^{14}(B_S)$. By Lemma~\ref{lem:normal-coords}, $\|h-B\|_{C^{16}(B_S)}\leq C_S\epsilon^{J+1}$. Since $\mathcal G_{\mathrm{euc}}(F_*)=0$, the right-hand side is bounded in $H^{14}(B_S)$ by $C_S(\|B\|+\epsilon^{J+1})$. Since $16>2+\frac{n}{2}$, the interior estimates and Sobolev embedding give
\begin{equation*}
\|w\|_{C^2(B_{\frac{3S}{4}})}
\leq C_S\|w\|_{H^{16}(B_{\frac{3S}{4}})}
\leq C_S\left(\|w\|_{L^2(B_S)}+\|B\|+\epsilon^{J+1}\right).
\end{equation*}

Let $v$ solve $L_*v=L_*(w-z)$ in $B_S$ with zero boundary values. Starting from the $H^2$ estimate \eqref{eq:ac-Dirichlet-estimate}, we iterate the interior $W^{2,p}$ estimates~\cite[Chapter 9]{GT} and Sobolev embeddings on nested balls in $B_{\frac{3S}{4}}$ until $p=2n$. We thus obtain
\begin{equation*}
\begin{aligned}
&\|v\|_{H^2(B_S)}+|v(0)|+|\nabla v(0)|\\
\leq &C_S\left(\|L_*(w-z)\|_{L^2(B_S)}+\|L_*(w-z)\|_{L^\infty(B_{\frac{3S}{4}})}\right)\\
\leq &C_S(\tau+\epsilon^2)\left(\|w\|_{H^2(B_S)}+\|B\|\right)+C_S\epsilon^{J+1},
\end{aligned}
\end{equation*}
where the last inequality follows from \eqref{eq:ac-path} and the above interior bound for $w$. Since $w-z-v$ solves the homogeneous equation and its boundary values contain only spherical harmonics of degrees zero and one, the normalization of $w$ and $z$ at the origin gives
\begin{equation*}
w-z-v=-v(0)\psi_0(s)-\psi_1(s)\nabla v(0)\cdot\theta.
\end{equation*}
This proves \eqref{eq:ac-linear-response-error}. Since $\|w\|_{H^2(B_S)}\leq\|z\|_{H^2(B_S)}+\|w-z\|_{H^2(B_S)}$, absorbing $C_S(\tau+\epsilon^2)\|w\|_{H^2(B_S)}$ gives \eqref{eq:ac-weighted-response-estimates}.
\end{proof}

\subsection{Expansion of the Pohozaev integral}
Let $h=\log g_\epsilon$ and set
\begin{equation*}
\mathcal{E}_2(h)=\frac{1}{2}\left.\frac{d^2}{d\tau^2}\right|_{\tau=0}\mathcal{G}_{\exp(\tau h)}(F_*).
\end{equation*}
Since $\mathcal{G}_{g_\epsilon}(F)=0$, we obtain from \eqref{eq:ac-source-offshell}
\begin{equation}\label{eq:ac-actual-source}\eqalias{eq:low-source-integral}
\mathcal{P}(F,S)=\frac{8}{(n-1)|\mathbb{S}^{n-1}|}\int_{B_S}p_Fe^{(n-4)F}\bigl(\mathcal{G}_{\exp h}(F)-\mathcal{G}_{\mathrm{euc}}(F)\bigr)\,dy.
\end{equation}
We will expand the integrand in $h$ and $w$ at $(0,0)$. We write
\begin{equation*}
\mathcal{Q}_S^{\mathrm{pure}}(B)=\frac{8}{(n-1)|\mathbb{S}^{n-1}|}\int_{B_S}p_*e^{(n-4)F_*}\mathcal{E}_2(B)\,dy
\end{equation*}
for the term quadratic in $B$. The mixed term is $\mathcal{J}_S(B,w)$ of Lemma~\ref{lem:scalar-mixed}. In $Q_{p_*,\varrho_*}$ we evaluate all functions at $s=S$.

\begin{proposition}\label{prop:pohoz-expansion}
Assume the hypotheses of Lemma~\ref{lem:ac-weighted-response}. For any $\eta>0$, if $\tau$ and $\epsilon$ are sufficiently small depending on $S$ and $\eta$, then
\begin{equation}\label{eq:ac-final-error-budget}\eqalias{eq:low-source-product}
\begin{aligned}
&\left|\mathcal{P}(\langle F\rangle,S)-\mathcal{Q}_S^{\mathrm{pure}}(B)
-\mathcal{J}_S(B,z)+\varrho_*^{n-4}Q_{p_*,\varrho_*}(z,z_t)\right|\\
\leq &\eta\left(\|B\|^2+\|w\|_{H^2(B_S)}^2\right)+C_{S,\eta}\epsilon^L.
\end{aligned}
\end{equation}
\end{proposition}
\begin{proof}
The integrand in \eqref{eq:ac-actual-source} is a smooth function of $h$, $w$ and their derivatives up to order two. It vanishes for $h=0$. By \eqref{eq:first-metric}, \eqref{eq:ac-normal-boundary-projection} and \eqref{eq:ac-weighted-metric}, the linear term satisfies
\begin{equation}\label{eq:ac-linear-pure-remainder}\eqalias{eq:low-pure-source}
\left|\int_{B_S}p_*e^{(n-4)F_*}\mathcal{E}_1(h,F_*)\,dy\right|
\leq C_S\|\operatorname{tr}h\|_{C^2(B_S)}\leq C_S\epsilon^L
\end{equation}
since $L\leq n$. In the third order remainder we bound one factor in $L^\infty$ and the other two in $L^2$. Taylor's formula gives
\begin{equation}\label{eq:ac-quadratic-source}\eqalias{eq:ac-source-L1}
\begin{aligned}
&\left|\mathcal{P}(F,S)-\mathcal{Q}_S^{\mathrm{pure}}(h)-\mathcal{J}_S(h,w)\right|\\
\leq &C_S\epsilon^L+C_S(\tau+\epsilon^2)\left(\|h\|_{C^2(B_S)}^2+\|w\|_{H^2(B_S)}^2\right).
\end{aligned}
\end{equation}
By polarization of $\mathcal{Q}_S^{\mathrm{pure}}$ and bilinearity of $\mathcal{J}_S$, replacing $h$ by $B$ and $w$ by $z$ in the quadratic terms introduces an error bounded by
\begin{equation}\label{eq:ac-source-error}
C_S\epsilon^{J+1}\left(\|B\|+\epsilon^{J+1}+\|w\|_{H^2(B_S)}\right)+C_S\|B\|\|w-z\|_{H^2(B_S)}.
\end{equation}

Since $\langle z\rangle=0$, we have $F-\langle F\rangle-z=(w-z)-\langle w-z\rangle$. At $s=S$, the values of $p$ and $\varrho$ for $\langle F\rangle$ differ from $p_*$ and $\varrho_*$ by at most $C_S\tau$. By \eqref{eq:ac-boundary-Taylor} and the trace theorem,
\begin{equation}\label{eq:ac-actual-boundary-transfer}
\begin{aligned}
&\left|\mathcal{P}(F,S)-\mathcal{P}(\langle F\rangle,S)-\varrho_*^{n-4}Q_{p_*,\varrho_*}(z,z_t)\right|\\
\leq &C_S\tau\|w\|_{H^2(B_S)}^2+C_S\|w-z\|_{H^2(B_S)}\left(\|w\|_{H^2(B_S)}+\|z\|_{H^2(B_S)}\right).
\end{aligned}
\end{equation}
By \eqref{eq:ac-weighted-metric}, $\|h\|_{C^2(B_S)}\leq C_S(\|B\|+\epsilon^{J+1})$. Combining \eqref{eq:ac-quadratic-source}--\eqref{eq:ac-actual-boundary-transfer} with \eqref{eq:ac-linear-response-error} and using Young's inequality, we obtain \eqref{eq:ac-final-error-budget}.
\end{proof}

\subsection{Maximization over the boundary values}
For fixed $B$, we maximize the quadratic expression in \eqref{eq:ac-final-error-budget} over all solutions of \eqref{eq:linear-correction} satisfying the normalization at the origin. Let
\begin{equation}\label{eq:ac-exact-Schur}
\mathcal{Q}_S(B)=\mathcal{Q}_S^{\mathrm{pure}}(B)
+\max_z\left\{\mathcal{J}_S(B,z)-\varrho_*^{n-4}Q_{p_*,\varrho_*}(z,z_t)\right\},
\end{equation}
where $z\in H^2(B_S)$, $z(0)=0$ and $\nabla z(0)=0$. By interior regularity, $z$ is smooth in $B_S$. The difference of two such solutions satisfies the homogeneous equation. Hence we can use \eqref{eq:ac-DN-positive} to estimate the difference between the maximum and the value at $z$.

\begin{lemma}\label{lem:opt-boundary}
For every $S\geq4$, the maximum in \eqref{eq:ac-exact-Schur} is attained at a unique solution $z_B$ depending linearly on $B$. Hence $\mathcal{Q}_S$ is a quadratic form in $B$. For every $z$ as in \eqref{eq:ac-exact-Schur}, we have
\begin{equation}\label{eq:NS}\eqalias{eq:low-boundary-deficit}
\begin{aligned}
&\mathcal{Q}_S^{\mathrm{pure}}(B)+\mathcal{J}_S(B,z)-\varrho_*^{n-4}Q_{p_*,\varrho_*}(z,z_t)\\
= &\mathcal{Q}_S(B)-\varrho_*^{n-4}Q_{p_*,\varrho_*}(z-z_B,(z-z_B)_t)\\
\leq &\mathcal{Q}_S(B)-c_S\|z-z_B\|_{H^2(B_S)}^2.
\end{aligned}
\end{equation}
\end{lemma}
\begin{proof}
Let $v\in H^2(B_S)$ satisfy $L_*v=0$ in $B_S$, $v(0)=0$ and $\nabla v(0)=0$. Then $v$ contains only spherical harmonics of degrees at least two. By \eqref{eq:ac-DN-positive} and \eqref{eq:ac-Dirichlet-estimate},
\begin{equation*}
\begin{aligned}
\varrho_*^{n-4}Q_{p_*,\varrho_*}(v,v_t)
&=\varrho_*^{n-4}\sum_{\ell\geq2}\sum_m a_\ell|\langle v(S,\cdot)Y_{\ell m}\rangle|^2\\
&\geq c_S\|v\|_{H^{\frac{3}{2}}(\partial B_S)}^2\geq c_S\|v\|_{H^2(B_S)}^2.
\end{aligned}
\end{equation*}
Since $\operatorname{div}\operatorname{div}B$ is a polynomial of degree at most $J-2$, the components of $z$ of degrees $\ell>J-2$ solve the homogeneous equation. By \eqref{eq:ac-general-Green}, which extends to $H^2(B_S)$ by density, these components do not contribute to $\mathcal{J}_S(B,z)$. By orthogonality in \eqref{eq:ac-boundary-quadratic} and the above inequality, the maximum over these components is attained only when they vanish.

If $J\leq3$, this gives $z_B=0$. Otherwise, it remains to maximize over the boundary values of degrees $2\leq\ell\leq J-2$. By Lemma~\ref{lem:ac-DN}, the solution depends linearly on $B$ and the boundary values. The quadratic part in these finitely many boundary values is negative definite by the above inequality. Thus the maximum is attained at a unique solution $z_B$ depending linearly on $B$.

Taking $v=z-z_B$, we evaluate the expression in \eqref{eq:ac-exact-Schur} at $z_B+\lambda v$. Its derivative at $\lambda=0$ vanishes and the coefficient of $\lambda^2$ is $-\varrho_*^{n-4}Q_{p_*,\varrho_*}(v,v_t)$. Taking $\lambda=1$ gives \eqref{eq:NS}.
\end{proof}

\begin{lemma}\label{lem:effective-negative}
Let $8\leq n\leq26$ and $J=\lfloor\frac{n-4}{2}\rfloor$. For $\mathcal{Q}_S$ defined by \eqref{eq:ac-exact-Schur}, there exist $S_0\geq4$ and $c>0$ depending only on $n$ such that
\begin{equation*}
\mathcal{Q}_S\left(\sum_{j=2}^J\epsilon^jH_j\right) \leq-c\sum_{j=2}^J\epsilon^{2j}\|H_j\|^2
\end{equation*}
for every $S\geq S_0$.
\end{lemma}
\begin{proof}
In $\mathcal{Q}_S^{\mathrm{pure}}$, the radial weight including the volume factor is $O(s^{7-n})$ and the terms involving $H_j$ and $H_k$ in $\mathcal{E}_2(B)$ are $O(s^{j+k-4})$ as $s\to\infty$. Hence only the square of the term of degree $J$ can give a logarithmic term, and only if $2J=n-4$.

By Corollary~\ref{cor:qa-critical-coefficient}, $\mathcal{Q}_S$ converges to a negative definite quadratic form on the subspace given by $2j<n-4$. If $2J<n-4$, the assertion follows since this space is finite dimensional. If $2J=n-4$, the same corollary gives
\begin{equation*}
\mathcal{Q}_S(B)\leq-2c\sum_{j=2}^{J-1}\epsilon^{2j}\|H_j\|^2
+C\epsilon^J\|H_J\|\sum_{j=2}^{J-1}\epsilon^j\|H_j\|
+(C-\kappa\log S)\epsilon^{2J}\|H_J\|^2
\end{equation*}
for some $\kappa>0$ and all sufficiently large $S$. Applying Young's inequality to the mixed terms and increasing $S_0$, we obtain the assertion.
\end{proof}

\subsection{The estimate on the rescaled ball}\label{sec:low-dimensional-completion}
We use \eqref{eq:NS} to control the error in Proposition~\ref{prop:pohoz-expansion}.

\begin{proposition}\label{prop:general-actual-core}\label{prop:ac-general-core}\label{lem:low-nojet-core}
For $5\leq n\leq26$, there exist $S_0\geq4$ and $c>0$ depending only on $n$ such that for every $S\geq S_0$ we have
\begin{equation}\label{eq:low-core-uncorrected}
\mathcal{P}(\langle F\rangle,S)
\leq-cQ_J(\epsilon)-c_S\|F-F_*\|_{H^{\frac{3}{2}}(\partial B_S)}^2+C_S\epsilon^L
\end{equation}
if $0<\epsilon<\epsilon_S$ and $\|F-F_*\|_{C^2(B_{2S})}\leq\tau_S$. Here $\epsilon_S,\tau_S,c_S,C_S>0$ depend only on $n$, $S$ and $C_g$. For $5\leq n\leq7$, we can take $S_0=4$.
\end{proposition}
\begin{proof}
Let $z$ and $z_B$ be as in Lemmas~\ref{lem:ac-weighted-response} and~\ref{lem:opt-boundary}. By Lemma~\ref{lem:effective-negative}, we have $\mathcal{Q}_S(B)\leq-4c\|B\|^2$ for large $S$ if $n\geq8$. If $5\leq n\leq7$, then $B=0$ and $\mathcal{Q}_S(0)=0$ for all $S\geq4$. Thus by \eqref{eq:ac-final-error-budget} and \eqref{eq:NS},
\begin{equation*}
\begin{aligned}
\mathcal{P}(\langle F\rangle,S)
\leq &-4c\|B\|^2-c_S\|z-z_B\|_{H^2(B_S)}^2\\
&+\eta\left(\|B\|^2+\|w\|_{H^2(B_S)}^2\right)+C_{S,\eta}\epsilon^L.
\end{aligned}
\end{equation*}
Since $z_B$ depends linearly on $B$, we have $\|z_B\|_{H^2(B_S)}\leq C_S\|B\|$. Hence by \eqref{eq:ac-weighted-response-estimates},
\begin{equation*}
\|w\|_{H^2(B_S)}^2\leq C_S\left(\|z-z_B\|_{H^2(B_S)}^2+\|B\|^2+\epsilon^L\right).
\end{equation*}
Taking $\eta$ sufficiently small depending on $S$, we have
\begin{equation*}
\eta\left(\|B\|^2+2\|w\|_{H^2(B_S)}^2\right)
\leq 3c\|B\|^2+c_S\|z-z_B\|_{H^2(B_S)}^2+C_S\epsilon^L.
\end{equation*}
Combining the above estimates, we obtain
\begin{equation*}
\mathcal{P}(\langle F\rangle,S)\leq-c\|B\|^2-c_S\|w\|_{H^2(B_S)}^2+C_S\epsilon^L.
\end{equation*}
Since $\|B\|^2=Q_J(\epsilon)$, the trace theorem gives \eqref{eq:low-core-uncorrected}.
\end{proof}

For $r>S\epsilon$, averaging \eqref{eq:conformal} over spheres introduces errors from the curvature of $g_o$ and the derivatives of $\log j$. We will bound these errors by adding $\mathcal{K}(r)I$ to $r^2A_{e^{2\langle f_o\rangle}g_{\mathrm{euc}}}$, where
\begin{equation*}
\mathcal{K}(r)=K_0Q_J(r)+K_{\mathrm{iso}}r^L.
\end{equation*}
Here $K_0$ depends only on $n$ and $C_g$. The constant $K_{\mathrm{iso}}$ depends on $n$, $C_g$ and an upper bound $\Lambda_{\mathrm{iso}}$ for $re^{f_o(r\theta)}$. We need to choose $S$ independently of $K_{\mathrm{iso}}$. Set
\begin{equation}\label{eq:radial-H}
\widehat{\mathcal{H}}(r)=\varrho(r)^{n-4}\left(4(\beta(r)+\mathcal{K}(r))^2-\varrho(r)^4\right).
\end{equation}

\begin{corollary}\label{cor:matching-radius}
Fix $K_0\geq0$. Under the assumptions of Proposition~\ref{prop:general-actual-core}, we can increase $S_0$ depending on $K_0$ and decrease $c$, $\tau_S$ and $\epsilon_S$ so that at $r=S\epsilon$,
\begin{equation}\label{eq:core}\eqalias{eq:ac-final-core}\eqalias{eq:low-core-corrected}
\widehat{\mathcal{H}}(r)\leq-cQ_J(\epsilon)-c_S\|F-F_*\|_{H^{\frac{3}{2}}(\partial B_S)}^2+C_S(1+K_{\mathrm{iso}}+K_{\mathrm{iso}}^2)\epsilon^L
\end{equation}
for every $K_{\mathrm{iso}}\geq0$. For $5\leq n\leq7$, the estimate holds for every $S\geq4$. Moreover,
\begin{equation}\label{eq:initial}
\begin{aligned}
& C^{-1}S^{-1}\leq\varrho(S\epsilon)\leq CS^{-1},\\
&\left|p(S\epsilon)-\frac{S^2-4}{S^2+4}\right|\leq S\tau_S,
\end{aligned}
\end{equation}
where $C$ is independent of $S$.
\end{corollary}
\begin{proof}
Since $|\langle f_o\rangle(S\epsilon)+\log\epsilon-F_*(S)|\leq\tau_S$ and $|p(S\epsilon)-p_*(S)|\leq S\tau_S$, we obtain \eqref{eq:initial} from \eqref{eq:radial-variables} and $Se^{F_*(S)}=\frac{4S}{S^2+4}$. Taking $\tau_S\leq S^{-3}$, we have $|\beta(S\epsilon)|\leq CS^{-2}$. Since $Q_J(S\epsilon)\leq S^{2J}Q_J(\epsilon)$ and $Q_J(\epsilon)\leq C\epsilon^4$, we can take $\epsilon_S$ so small that $K_0Q_J(S\epsilon)\leq S^{-2}$. Hence at $r=S\epsilon$,
\begin{equation*}
\begin{aligned}
4\varrho(r)^{n-4}\left|(\beta(r)+\mathcal{K}(r))^2-\beta(r)^2\right|
\leq &CK_0S^{2J+2-n}Q_J(\epsilon)\\
&+C_S(K_{\mathrm{iso}}+K_{\mathrm{iso}}^2)\epsilon^L.
\end{aligned}
\end{equation*}
Since $2J+2<n$, the first term is at most $\frac{c}{2}Q_J(\epsilon)$ for large $S$, where $c$ is as in \eqref{eq:low-core-uncorrected}. It vanishes if $5\leq n\leq7$. This proves \eqref{eq:ac-final-core}.
\end{proof}

\section{Propagation of the Pohozaev estimate on annuli}\label{sec:outer-comparison}

For $r\geq S\epsilon$ we want to bound $r^2e^{f_o(r\theta)}$ from above and below by constant multiples of $\epsilon$. Since $p=-1-r\partial_r\langle f_o\rangle$, we have
\begin{equation*}
\log\frac{r^2e^{\langle f_o\rangle(r)}}{(S\epsilon)^2e^{\langle f_o\rangle(S\epsilon)}}=\int_{S\epsilon}^r(1-p(s))\,\frac{ds}{s}.
\end{equation*}

We first bound the oscillation of $f_o$ on each sphere. To estimate the integral we will use the upper bound for $\widehat{\mathcal{H}}$ at $S\epsilon$ and a differential inequality for $\widehat{\mathcal{H}}$.

Let $x=r\theta$ and $t=\log r$. We write $\nabla_\gamma$ and $\Delta_\gamma$ for the gradient and the Laplacian on $(\mathbb{S}^{n-1},\gamma(r))$.

\begin{lemma}\label{lem:annular-derivatives}
Let $g$ be a smooth metric in normal coordinates on $B_{r_g}$ with $C_g^{-1}I\leq g\leq C_g I$ and $\|g\|_{C^{80}(B_{r_g})}\leq C_g$. Let $f$ be an admissible solution of \eqref{eq:f-equation} on this ball. If $0<2r\leq r_g$ and
\begin{equation*}
\sup_{\frac{r}{2}<|x|<2r}|x|e^{f(x)}\leq \Lambda_{\mathrm{iso}}
\end{equation*}
for some $\Lambda_{\mathrm{iso}}\geq1$, then $f$ satisfies
\begin{equation}\label{eq:grad}
\sup_{\theta\in\mathbb{S}^{n-1}}\left(r|f_r(r,\theta)|+|\nabla_\gamma f(r,\theta)|+r^2|\nabla_g^2f(r,\theta)|_g\right)\leq C_{\mathrm{iso}},
\end{equation}
where $C_{\mathrm{iso}}$ depends only on $n$, $\Lambda_{\mathrm{iso}}$ and $C_g$.
\end{lemma}
\begin{proof}
Let $F(y)=f(ry)+\log r$. Then $F$ satisfies \eqref{eq:f-equation} for $g(ry)$ and $e^F\leq2\Lambda_{\mathrm{iso}}$ on $\frac{1}{2}<|y|<2$. By \eqref{eq:local-log},
\begin{equation*}
\sup_{|y|=1}\left(|\nabla_y F|^2+|\nabla_{g(ry)}^2 F|_{g(ry)}\right)\leq C_{\mathrm{iso}}.
\end{equation*}
Scaling back gives \eqref{eq:grad}.
\end{proof}

\subsection{The averaged Schouten tensor and the cone inequality}

We compare the average of $A_{e^{2f}g}$ with $A_{e^{2\langle f\rangle}g_{\mathrm{euc}}}$ in \eqref{eq:radial-eigenvalues}.

\begin{lemma}\label{lem:covariance}
Let $f$ be an admissible solution of \eqref{eq:f-equation} on an annulus in normal coordinates. Set
\begin{equation*}
D=\operatorname{diag}\left(\langle(A_g)_{rr}\rangle,
\frac{1}{n-1}\left\langle J_g-(A_g)_{rr}-(\partial_r\log j)f_r-\frac{1}{r^2}\Delta_\gamma f\right\rangle I_{n-1}\right).
\end{equation*}
Then
\begin{equation}\label{eq:cone}
A_{e^{2\langle f\rangle}g_{\mathrm{euc}}}+D\in\Gamma_2^+ \quad\text{and}\quad \sigma_2(A_{e^{2\langle f\rangle}g_{\mathrm{euc}}}+D)\geq\frac{n(n-1)}{8}e^{4\langle f\rangle}.
\end{equation}
\end{lemma}
\begin{proof}
In polar coordinates, we have $(\nabla_g^2f)_{rr}=f_{rr}$ and
\begin{equation*}
\operatorname{tr}_{T\partial B_r}\nabla_g^2f =\left(\frac{n-1}{r}+\partial_r\log j\right)f_r+\frac{1}{r^2}\Delta_\gamma f.
\end{equation*}
In a $g$-orthonormal frame with first vector $\partial_r$, we average $A_{e^{2f}g}$ over orthogonal changes of the tangential frame and then over $\theta$. By \eqref{eq:conformal}, we obtain
\begin{equation}\label{eq:average}
\overline A=A_{e^{2\langle f\rangle}g_{\mathrm{euc}}}+D+\mathcal{V}-\frac{1}{2}(\operatorname{tr}\mathcal{V})I,
\end{equation}
where
\begin{equation*}
\mathcal{V}=\operatorname{diag}\left(\bigl\langle(f_r-\partial_r\langle f\rangle)^2\bigr\rangle,\frac{\langle|\nabla_\gamma f|^2\rangle}{(n-1)r^2}I_{n-1}\right).
\end{equation*}
Since $\mathcal{V}\geq0$, we have $|\mathcal{V}|^2\leq(\operatorname{tr}\mathcal{V})^2$ and
\begin{equation*}
\begin{aligned}
\operatorname{tr}\left(\frac{1}{2}(\operatorname{tr}\mathcal{V})I-\mathcal{V}\right)
&=\frac{n-2}{2}\operatorname{tr}\mathcal{V},\\
\sigma_2\left(\frac{1}{2}(\operatorname{tr}\mathcal{V})I-\mathcal{V}\right)
&\geq\frac{(n-1)(n-4)}{8}(\operatorname{tr}\mathcal{V})^2\geq0.
\end{aligned}
\end{equation*}
Thus $\frac{1}{2}(\operatorname{tr}\mathcal{V})I-\mathcal{V}\in\overline{\Gamma_2^+}$. By convexity, $\overline A\in\Gamma_2^+$ and hence $A_{e^{2\langle f\rangle}g_{\mathrm{euc}}}+D\in\Gamma_2^+$ by \eqref{eq:average}. Since $\sqrt{\sigma_2}$ is concave and homogeneous of degree one, we have
\begin{equation*}
\begin{aligned}
\sqrt{\sigma_2(A_{e^{2\langle f\rangle}g_{\mathrm{euc}}}+D)}
\geq &\sqrt{\sigma_2(\overline A)}
\geq\left\langle\sqrt{\sigma_2(g^{-1}A_{e^{2f}g})}\right\rangle\\
= &\sqrt{\frac{n(n-1)}{8}}\,\langle e^{2f}\rangle
\geq\sqrt{\frac{n(n-1)}{8}}\,e^{2\langle f\rangle}.
\end{aligned}
\end{equation*}
This proves \eqref{eq:cone}.
\end{proof}

To use the negative terms in \eqref{eq:core}, we need a bound independent of $\Lambda_{\mathrm{iso}}$ for the curvature terms in $D$.

\begin{lemma}\label{lem:geometry}
Let $g=g_o$ be as in Lemma~\ref{lem:normal-coords}, $J$ as in \eqref{eq:threshold} and $L=2J+2$. There exists a constant $K_0>0$ depending only on $n$ and $C_g$ such that
\begin{equation}\label{eq:geometry}
r^2\left(|\langle J_g\rangle|+|\langle(A_g)_{rr}\rangle|\right)\leq K_0Q_J(r)+Cr^L.
\end{equation}
If \eqref{eq:grad} holds, we can choose $K_{\mathrm{iso}}>0$ in the definition of $\mathcal{K}$ preceding \eqref{eq:radial-H} so that
\begin{equation}\label{eq:delta}
r^2D\leq\mathcal{K}(r)I.
\end{equation}
\end{lemma}
\begin{proof}
Let $h=\log g$ and $\vartheta=\operatorname{tr}h=\log\det g$. Since $h(x)x=0$, applying \eqref{eq:ac-normal-boundary-projection} with $\rho\equiv1$ on $B_r$ and differentiating in $r$ gives
\begin{equation*}
\langle\operatorname{div}\operatorname{div}h\rangle
=-\frac{1}{r^{n-1}}\frac{d}{dr}\left(r^{n-2}\langle\vartheta\rangle\right).
\end{equation*}
By the first variation formula for the scalar curvature and the expression for the radial Ricci curvature in polar coordinates, we have
\begin{equation*}
\begin{aligned}
\left.\frac{d}{d\tau}\right|_{\tau=0} R_{\exp(\tau h)}
&=\operatorname{div}\operatorname{div}h-\Delta\vartheta,\\
\left.\frac{d}{d\tau}\right|_{\tau=0} (\operatorname{Ric}_{\exp(\tau h)})_{rr}
&=-\frac{1}{2}\partial_{rr}\vartheta-\frac{1}{r}\partial_r\vartheta.
\end{aligned}
\end{equation*}
Since $\sum_{k=0}^2r^k|\nabla^k\vartheta|\leq Cr^n$ by Lemma~\ref{lem:normal-coords}, the linear terms in $r^2\langle J_g\rangle$ and $r^2\langle(A_g)_{rr}\rangle$ are $O(r^n)$.

On $\frac{1}{2}<|y|<2$, Lemma~\ref{lem:normal-coords} and the equivalence of norms on homogeneous polynomials give
\begin{equation*}
\|h(r\,\cdot)\|_{C^2}\leq\sum_{j=2}^Jr^j\|H_j\|_{C^2}+Cr^{J+1}
\leq C\left(\sum_{j=2}^Jr^j\|H_j\|+r^{J+1}\right).
\end{equation*}
Expanding the curvature of $g(r\,\cdot)$ at $g_{\mathrm{euc}}$, we obtain
\begin{equation*}
r^2\left(|\langle J_g\rangle|+|\langle(A_g)_{rr}\rangle|\right)\leq C\|h(r\,\cdot)\|_{C^2}^2+Cr^n
\leq K_0Q_J(r)+Cr^L.
\end{equation*}

Since $dv_\gamma=j\,d\theta$ and $\log j=\frac{1}{2}\vartheta$, integration by parts gives
\begin{equation*}
\langle\Delta_\gamma f\rangle=\langle \nabla_\gamma\log j\cdot \nabla_\gamma f\rangle
=\frac{1}{2}\langle \nabla_\gamma\vartheta\cdot \nabla_\gamma f\rangle.
\end{equation*}
Thus \eqref{eq:grad} gives
\begin{equation*}
\left|\left\langle r^2(\partial_r\log j)f_r+\Delta_\gamma f\right\rangle\right|
\leq C\left\langle r|\vartheta_r|\,r|f_r|+|\nabla_\gamma\vartheta|\,|\nabla_\gamma f|\right\rangle
\leq C_{\mathrm{iso}}r^n,
\end{equation*}
which together with \eqref{eq:geometry} gives \eqref{eq:delta} since $L\leq n$.
\end{proof}

We use \eqref{eq:delta} in \eqref{eq:cone} to derive a differential inequality for $\widehat{\mathcal{H}}$.

\begin{proposition}\label{prop:drift}
Let $f$ and $D$ be as in Lemma~\ref{lem:covariance}. Suppose that \eqref{eq:delta} holds with $K_0$ and $K_{\mathrm{iso}}$ as in Lemma~\ref{lem:geometry}. Then
\begin{equation}\label{eq:radialcone}
\beta+\mathcal{K}>0,\quad p^2<1+2\mathcal{K},\quad (\beta+\mathcal{K})\left(p_t+\frac{n-4}{2}\beta+\frac{n}{2}\mathcal{K}\right) \geq\frac{n}{8}\varrho^4.
\end{equation}
On every interval where $p\geq0$, we have
\begin{equation}\label{eq:drift}
\widehat{\mathcal{H}}_t\leq8\varrho^{n-4}(\beta+\mathcal{K})(\mathcal{K}_t+2p\mathcal{K}).
\end{equation}
In particular, if $\mathcal{K}\leq\frac{1}{2}$ and $p\geq0$, then
\begin{equation}\label{eq:budget}
\widehat{\mathcal{H}}_t\leq \varrho^{n-4}(\beta+\mathcal{K})\bigl(CQ_J(r)+C_{\mathrm{iso}}r^L\bigr),
\end{equation}
where $C$ depends only on $n$ and $C_g$.
\end{proposition}
\begin{proof}
By \eqref{eq:cone}, \eqref{eq:delta} and \eqref{eq:radial-eigenvalues}, we have
\begin{equation*}
\operatorname{diag}(p_t-\beta+\mathcal{K},\beta+\mathcal{K},\dots,\beta+\mathcal{K}) =r^2A_{e^{2\langle f\rangle}g_{\mathrm{euc}}}+\mathcal{K}I
\geq r^2(A_{e^{2\langle f\rangle}g_{\mathrm{euc}}}+D)\in\Gamma_2^+.
\end{equation*}
The radial eigenvalue $(n-1)(\beta+\mathcal{K})$ of the first Newton tensor on the left is positive. Hence $p^2<1+2\mathcal{K}$. By the monotonicity of $\sigma_2$,
\begin{equation*}
\sigma_2(r^2A_{e^{2\langle f\rangle}g_{\mathrm{euc}}}+\mathcal{K} I)
=(n-1)(\beta+\mathcal{K})\left(p_t+\frac{n-4}{2}\beta+\frac{n}{2}\mathcal{K}\right)
\geq\frac{n(n-1)}{8}\varrho^4.
\end{equation*}
This proves \eqref{eq:radialcone}.

Since $\varrho_t=-p\varrho$ and $\beta_t=-pp_t$, for $p\geq0$ we obtain from \eqref{eq:radial-H} and \eqref{eq:radialcone}
\begin{equation*}
\begin{aligned}
\frac{\widehat{\mathcal{H}}_t}{\varrho^{n-4}}
= &-8p\left[(\beta+\mathcal{K})\left(p_t+\frac{n-4}{2}\beta+\frac{n}{2}\mathcal{K}\right)-\frac{n}{8}\varrho^4\right]\\
&+8(\beta+\mathcal{K})(\mathcal{K}_t+2p\mathcal{K})\\
\leq &8(\beta+\mathcal{K})(\mathcal{K}_t+2p\mathcal{K}).
\end{aligned}
\end{equation*}
This proves \eqref{eq:drift}. If $\mathcal{K}\leq\frac{1}{2}$, then $p<2$ by \eqref{eq:radialcone}. Since
\begin{equation*}
\mathcal{K}_t+2p\mathcal{K}\leq K_0(2J+2p)Q_J(r)+K_{\mathrm{iso}}(L+2p)r^L,
\end{equation*}
we obtain \eqref{eq:budget}.
\end{proof}

\subsection{Integration of the differential inequality}\label{sec:critical-b-propagation}

For $J$ as in \eqref{eq:threshold} and $L=2J+2$, recall that
\begin{equation*}
Q_J(r)=\sum_{j=2}^Jr^{2j}\|H_j\|^2,\quad \mathcal{K}(r)=K_0Q_J(r)+K_{\mathrm{iso}}r^L.
\end{equation*}
If $5\leq n\leq7$, then $Q_J=0$. For even $n\geq8$, we have $2J=n-4$. In this case, replacing $\beta+\mathcal{K}$ by $1$ in \eqref{eq:budget} would give a logarithmic term even for $\varrho(s)=\frac{\epsilon}{s}$, since
\begin{equation*}
\int_{S\epsilon}^r\varrho(s)^{n-4}s^{2J}\,\frac{ds}{s}=\epsilon^{2J}\log\frac{r}{S\epsilon}.
\end{equation*}
We will show that the integral of $\beta+\mathcal{K}$ with respect to $\frac{ds}{s}$ is small. This allows us to absorb the contribution of $Q_J$ into the negative term in \eqref{eq:core}.

In the following lemma $c$ and $C$ are independent of $S$, $\Lambda_{\mathrm{iso}}$, $\epsilon$ and $\rho_{\mathrm{iso}}$. Once $S$ is fixed, $C_{\mathrm{iso}}$ and $\rho_0$ depend on $S$ and $\Lambda_{\mathrm{iso}}$, but are independent of $\epsilon$ and $\rho_{\mathrm{iso}}$.

\begin{lemma}\label{lem:radial-estimate}\label{thm:propagation}\label{thm:critical-b-propagation}\label{thm:low-nojet-propagation}
Fix $0<p_0<1$ and suppose that $0<S\epsilon<\frac{\rho_{\mathrm{iso}}}{2}$. Let $\varrho$ and $p$ be $C^1$ functions on $[S\epsilon,\frac{\rho_{\mathrm{iso}}}{2}]$ with $\varrho>0$. Let $\beta=\frac{1-p^2}{2}$ and define $\widehat{\mathcal{H}}$ by \eqref{eq:radial-H}. Suppose that
\begin{equation*}
\varrho_t=-p\varrho,\qquad \beta+\mathcal{K}>0
\end{equation*}
and that \eqref{eq:budget} holds whenever $p\geq0$ and $\mathcal{K}\leq\frac{1}{2}$. Assume that $p(S\epsilon)>p_0$, the two-sided bound for $\varrho(S\epsilon)$ in \eqref{eq:initial} holds and
\begin{equation*}
\widehat{\mathcal{H}}(S\epsilon)\leq-cQ_J(\epsilon)+C_{\mathrm{iso}}\epsilon^L.
\end{equation*}
If $S$ is sufficiently large, independently of $\Lambda_{\mathrm{iso}}$, then there exists $\rho_0>0$ such that for $S\epsilon\leq r\leq\min\{\frac{\rho_{\mathrm{iso}}}{2},\rho_0\}$ we have $p(r)>p_0$,
\begin{equation}\label{eq:critical-sharp}
C^{-1}\epsilon\leq r\varrho(r)\leq C\epsilon
\end{equation}
and
\begin{equation}\label{eq:tail}\eqalias{eq:low-tail}
\widehat{\mathcal{H}}(r)\leq-\frac{c}{2}Q_J(\epsilon)+C_{\mathrm{iso}}r^L\varrho(r)^{n-4}.
\end{equation}
\end{lemma}
\begin{proof}
Since $\|H_j\|\leq C$ by Lemma~\ref{lem:normal-coords}, we can choose $\rho_0$ so that $\mathcal{K}(\rho_0)\leq\frac{1}{2}$. We may assume that $S\epsilon\leq\rho_0$, since otherwise the conclusion is vacuous. We prove by continuity that $p(r)\geq p_0$ and
\begin{equation}\label{eq:radial-integral}
\int_{S\epsilon}^r(\beta(s)+\mathcal{K}(s))\,\frac{ds}{s}\leq\frac{1}{S}.
\end{equation}
Both inequalities are strict at $S\epsilon$. Suppose they hold on $[S\epsilon,r]$. Since $\partial_t\log(r\varrho)=1-p$, $|1-p|=\frac{2|\beta|}{1+p}$ and $\beta+\mathcal{K}>0$, we have
\begin{equation*}
\left|\log\frac{r\varrho(r)}{S\epsilon\,\varrho(S\epsilon)}\right|\leq\int_{S\epsilon}^r|1-p(s)|\,\frac{ds}{s}
\leq\frac{2}{S}+2\int_0^{\rho_0}\mathcal{K}(s)\,\frac{ds}{s}
\leq\frac{2}{S}+\frac{1}{2}\mathcal{K}(\rho_0).
\end{equation*}
Together with the bound for $\varrho(S\epsilon)$ in \eqref{eq:initial}, this gives \eqref{eq:critical-sharp} on $[S\epsilon,r]$.

Since $2j\leq n-4$ for $2\leq j\leq J$ and $L>n-4$, by \eqref{eq:critical-sharp} we have
\begin{equation*}
\begin{aligned}
\varrho(s)^{n-4}Q_J(s)&\leq C\sum_{j=2}^J\epsilon^{2j}\left(\frac{\epsilon}{s}\right)^{n-4-2j}\|H_j\|^2\leq CQ_J(\epsilon),\\
\epsilon^L+s^L\varrho(s)^{n-4}&\leq C\epsilon^{n-4}s^{L-(n-4)}\leq Cr^L\varrho(r)^{n-4}
\end{aligned}
\end{equation*}
for $S\epsilon\leq s\leq r$. Integrating \eqref{eq:budget} and using \eqref{eq:radial-integral}, we obtain
\begin{equation}\label{eq:absorb}\eqalias{eq:critical-lower-jet-integral}\eqalias{eq:critical-E-integral}\eqalias{eq:critical-M-integral}
\begin{aligned}
&\widehat{\mathcal{H}}(r)-\widehat{\mathcal{H}}(S\epsilon)\\
\leq &\frac{C}{S}Q_J(\epsilon)+C_{\mathrm{iso}}\int_{S\epsilon}^r\varrho(s)^{n-4}(\beta(s)+\mathcal{K}(s))s^L\,\frac{ds}{s}\\
\leq &\frac{C}{S}Q_J(\epsilon)+\frac{C_{\mathrm{iso}}}{S}r^L\varrho(r)^{n-4}.
\end{aligned}
\end{equation}
If $\frac{C}{S}\leq\frac{c}{2}$, then \eqref{eq:tail} follows from \eqref{eq:absorb} and the assumption on $\widehat{\mathcal{H}}(S\epsilon)$.

It follows from \eqref{eq:radial-H}, \eqref{eq:critical-sharp} and \eqref{eq:tail} that
\begin{equation}\label{eq:critical-small-b}
0<\beta+\mathcal{K}\leq\frac{1}{2}\varrho^2+C_{\mathrm{iso}}r^{J+1}
\leq C\left(\frac{\epsilon}{r}\right)^2+C_{\mathrm{iso}}r^{J+1}.
\end{equation}
Thus
\begin{equation*}
\beta(r)+\mathcal{K}(r)+\int_{S\epsilon}^r(\beta(s)+\mathcal{K}(s))\,\frac{ds}{s}
\leq CS^{-2}+C_{\mathrm{iso}}\rho_0^{J+1}<\min\left\{\frac{1}{2S},\frac{1-p_0}{2}\right\}
\end{equation*}
if we first take $S$ sufficiently large and then $\rho_0$ sufficiently small. Since $1-p\leq2(\beta+\mathcal{K})$, we have $p>p_0$ and the inequality in \eqref{eq:radial-integral} is strict. The conclusion follows by continuity.
\end{proof}

\subsection{Uniform estimates near a blow-up point}\label{sec:uniform-local-input}

In selecting the blow-up points, we need to choose $S$ and the upper bounds for $\epsilon$ and $\|F-F_*\|_{C^2(B_{2S})}$ before we know the bound for $re^{f_o(r\theta)}$.

\begin{proposition}\label{prop:uniform-local-input}\label{cor:eightannulus}
Fix $0<p_0<1$ and let $S$ be sufficiently large depending only on $n$, $C_g$ and $p_0$. There exist $\tau_*,\epsilon_*>0$ such that for each $\Lambda_{\mathrm{iso}}\geq1$ there are $\rho_0,C_{\mathrm{iso}}>0$ with the following property. Let $o$ be a critical point of a positive solution $u$ of \eqref{eq:main}. Let $f_o$, $\epsilon$ and $F$ be as in Lemma~\ref{lem:normal-coords}. Suppose that $\epsilon<\epsilon_*$ and
\begin{equation}\label{eq:gensel-core}\eqalias{eq:annular-hypotheses}
\|F-F_*\|_{C^2(B_{2S})}\leq\tau_*.
\end{equation}
If for some $\rho_{\mathrm{iso}}>0$ we have
\begin{equation}\label{eq:gensel-isolation}\eqalias{eq:annular-bound}
4S\epsilon<\rho_{\mathrm{iso}}\leq r_g,\quad re^{f_o(r\theta)}\leq \Lambda_{\mathrm{iso}}\quad\text{for }0<r<\rho_{\mathrm{iso}}\text{ and }\theta\in\mathbb{S}^{n-1},
\end{equation}
then
\begin{equation}\label{eq:gensel-tail}
C_{\mathrm{iso}}^{-1}\frac{\epsilon}{\epsilon^2+r^2} \leq e^{f_o(r\theta)}\leq C_{\mathrm{iso}}\frac{\epsilon}{\epsilon^2+r^2} \quad\text{for }0\leq r\leq\min\left\{\frac{\rho_{\mathrm{iso}}}{2},\rho_0\right\}.
\end{equation}
For $S\epsilon\leq r\leq\min\{\frac{\rho_{\mathrm{iso}}}{2},\rho_0\}$, we also have $p(r)\geq p_0$ and
\begin{equation}\label{eq:gensel-slope}\eqalias{eq:even-slope}
|1-p(r)|\leq C_{\mathrm{iso}}\left[\left(\frac{\epsilon}{r}\right)^2+r^a\right],
\quad\text{where}\quad a=\min\{4,J+1\}.
\end{equation}
\end{proposition}
\begin{proof}
By Lemma~\ref{lem:geometry}, we can choose $K_0$ independently of $\Lambda_{\mathrm{iso}}$. For each $\Lambda_{\mathrm{iso}}$, we choose $K_{\mathrm{iso}}$ so that \eqref{eq:delta} holds for $0<r\leq\frac{\rho_{\mathrm{iso}}}{2}$ by \eqref{eq:gensel-isolation} and Lemma~\ref{lem:annular-derivatives}. By Proposition~\ref{prop:drift}, we have $\beta+\mathcal{K}>0$ and \eqref{eq:budget} holds if $p\geq0$ and $\mathcal{K}\leq\frac{1}{2}$.

The initial bounds on $\widehat{\mathcal{H}}(S\epsilon)$ and $\varrho(S\epsilon)$ in Lemma~\ref{lem:radial-estimate} follow from \eqref{eq:core}--\eqref{eq:initial} of Corollary~\ref{cor:matching-radius}. Since $\tau_S$ and $\epsilon_S$ are independent of $K_{\mathrm{iso}}$, we can first take $S$ sufficiently large and then take $\tau_*=\tau_S$ and $\epsilon_*=\epsilon_S$ sufficiently small so that $p(S\epsilon)>p_0$.

For $r\geq S\epsilon$, \eqref{eq:critical-sharp} and the oscillation bound $|f_o(r\theta)-\langle f_o\rangle(r)|\leq C_{\mathrm{iso}}$ from \eqref{eq:grad} give \eqref{eq:gensel-tail}. For $0\leq r\leq S\epsilon$, \eqref{eq:gensel-core} gives
\begin{equation*}
e^{-\tau_*}\frac{4\epsilon}{4\epsilon^2+r^2}\leq e^{f_o(r\theta)}\leq e^{\tau_*}\frac{4\epsilon}{4\epsilon^2+r^2}.
\end{equation*}

Finally, \eqref{eq:gensel-slope} follows from \eqref{eq:critical-small-b} and
\begin{equation*}
|1-p|\leq2(\beta+\mathcal{K})+2\mathcal{K},\quad \mathcal{K}(r)\leq C_{\mathrm{iso}}r^4.
\end{equation*}
\end{proof}

\begin{lemma}\label{lem:angular-energy}
Under the assumptions of Proposition~\ref{prop:uniform-local-input}, let $\varphi=f_o-\langle f_o\rangle$. Then
\begin{equation*}
\frac{n-2}{2}\left\langle\varphi_t^2+|\nabla_\gamma\varphi|^2\right\rangle \leq p_t+\frac{n-2}{2}(1-p^2)+C_{\mathrm{iso}} r^4
\end{equation*}
for $S\epsilon\leq r\leq\min\{\frac{\rho_{\mathrm{iso}}}{2},\rho_0\}$. Moreover, if $S\epsilon\leq r_1\leq r_2\leq\min\{\frac{\rho_{\mathrm{iso}}}{2},\rho_0\}$, then
\begin{equation}\label{eq:gensel-angular}
\int_{r_1}^{r_2} \left\langle\varphi_t^2+|\nabla_\gamma\varphi|^2\right\rangle \frac{dr}{r} \leq C_{\mathrm{iso}}\left[\left(\frac{\epsilon}{r_1}\right)^2+r_2^a\right],
\end{equation}
where $a$ is defined in \eqref{eq:gensel-slope} and $C_{\mathrm{iso}}$ is independent of $\rho_{\mathrm{iso}}$ and $\epsilon$.
\end{lemma}
\begin{proof}
Taking the trace in \eqref{eq:average} and using \eqref{eq:radial-eigenvalues}, we obtain
\begin{equation*}
0<r^2\operatorname{tr}\overline A
=p_t+(n-2)\beta+r^2\operatorname{tr}D-\frac{n-2}{2}\left\langle\varphi_t^2+|\nabla_\gamma\varphi|^2\right\rangle.
\end{equation*}
Since $r^2\operatorname{tr}D\leq n\mathcal{K}(r)\leq C_{\mathrm{iso}}r^4$ by \eqref{eq:delta}, this proves the first inequality. By \eqref{eq:gensel-slope}, both $|p(r_2)-p(r_1)|$ and $\int_{r_1}^{r_2}|1-p^2|\,\frac{dr}{r}$ are bounded by $C_{\mathrm{iso}}[(\frac{\epsilon}{r_1})^2+r_2^a]$. Integrating the first inequality gives \eqref{eq:gensel-angular}.
\end{proof}

\section{Separation of concentration points}\label{sec:odd-global-transfer}
Let $u_j>0$ solve \eqref{eq:main} and suppose that $\max_Mu_j\to\infty$. Set $f_j=\frac{4}{n-4}\log u_j$. We first select local maxima of $u_j$ at which Proposition~\ref{prop:uniform-local-input} applies. We then show that the distances between these points have a positive lower bound independent of $j$.

For each selected point $z_{ij}$, we write
\begin{equation*}
\epsilon_{ij}=\frac{1}{u_j(z_{ij})^{4/(n-4)}},\quad f_{ij}=(f_j-\chi_{z_{ij}})\circ\Xi_{z_{ij}}\quad\text{and}\quad F_{ij}(y)=f_{ij}(\epsilon_{ij}y)+\log\epsilon_{ij}.
\end{equation*}
Fix $0<p_0<1$ and let $S$, $\tau_*$ and $\epsilon_*$ be as in Proposition~\ref{prop:uniform-local-input}. Decreasing $\epsilon_*$ if necessary, we assume that $32S\epsilon_*<r_g$.

\begin{proposition}\label{prop:finite-selection}
For all sufficiently large $j$, there exists a finite set $P_j=\{z_{ij}:1\leq i\leq N_j\}$ of local maxima of $u_j$ with $u_j(z_{1j})=\max_Mu_j$ such that
\begin{equation}\label{eq:selection-approximation}
\epsilon_{ij}<\epsilon_*\quad\text{and}\quad \|F_{ij}-F_*\|_{C^2(B_{2S})}\leq\tau_*\quad\text{for }1\leq i\leq N_j.
\end{equation}

Let $d_{ij}=\min\{r_g,d_g(z_{ij},P_j\setminus\{z_{ij}\})\}$, with $d_{1j}=r_g$ if $N_j=1$. Then for some $\Lambda\geq1$ independent of $j$,
\begin{equation}\label{eq:gensel-selection}
d_{ij}>32S\epsilon_{ij}\quad\text{and}\quad e^{f_j(x)}\min\{r_g,d_g(x,P_j)\}\leq\Lambda\quad\text{for all }x\in M.
\end{equation}
In particular, $re^{f_{ij}(r\theta)}\leq C_g\Lambda$ for $0<r<\frac{d_{ij}}{8}$ and $\theta\in\mathbb{S}^{n-1}$.
\end{proposition}
\begin{proof}
Let $P_j$ consist of all local maxima $z$ of $u_j$ satisfying \eqref{eq:selection-approximation} for which $z$ is the only critical point of $u_j$ in $\overline{B^g_{32S\epsilon}(z)}$, where $\epsilon=e^{-f_j(z)}$. Since $\nabla^2 F_*(0)=-\frac{1}{2}I$ and $\nabla F_*(y)\neq0$ for $y\neq0$, by Lemma~\ref{lem:first-bubble} every global maximum belongs to $P_j$ for large $j$. By the definition of $P_j$, for any two distinct points $z_{ij},z_{hj}\in P_j$, we have
\begin{equation*}
d_g(z_{ij},z_{hj})>32S\max\{\epsilon_{ij},\epsilon_{hj}\}\geq32S\epsilon_{1j}.
\end{equation*}
Thus $P_j$ is finite and $d_{ij}>32S\epsilon_{ij}$.

Suppose that the second estimate in \eqref{eq:gensel-selection} fails. Let $y_j$ maximize $e^{f_j(x)}\min\{r_g,d_g(x,P_j)\}$ on $M$ and set
\begin{equation*}
b_j=\min\{r_g,d_g(y_j,P_j)\},\qquad \lambda_j=e^{-f_j(y_j)}.
\end{equation*}
After passing to a subsequence, $\frac{b_j}{\lambda_j}\to\infty$ and $\lambda_j\to0$. By the triangle inequality and the choice of $y_j$, for each fixed $L>0$ and all sufficiently large $j$,
\begin{equation}\label{eq:selection-max}
(f_j\circ\exp_{y_j}^g)(\lambda_j y)+\log\lambda_j\leq\log\frac{b_j}{b_j-\lambda_j L}\quad\text{for }|y|\leq L.
\end{equation}
The left-hand side vanishes at the origin and the right-hand side tends to zero. Thus every locally uniform limit has a maximum at the origin. As in the proof of Lemma~\ref{lem:first-bubble}, we obtain
\begin{equation*}
(f_j\circ\exp_{y_j}^g)(\lambda_j\,\cdot)+\log\lambda_j\longrightarrow F_*\quad\text{in }C^\infty_{\mathrm{loc}}(\mathbb{R}^n).
\end{equation*}
Hence $u_j$ has a local maximum $z_j$ with $d_g(y_j,z_j)=o(\lambda_j)$ and $f_j(z_j)+\log\lambda_j\to0$. For large $j$, $z_j$ is the only critical point in $B^g_{64S\lambda_j}(y_j)$. We choose the frame at $z_j$ by parallel transport from $y_j$. The above estimates and the smooth dependence of the exponential map on the center imply that the change of rescaled normal coordinates converges smoothly to the identity on fixed balls. By \eqref{eq:normal-rescaling-error}, the same convergence to $F_*$ holds in conformal normal coordinates at $z_j$ with scale $e^{-f_j(z_j)}$. Thus $z_j\in P_j$, contradicting $b_j\leq d_g(y_j,z_j)=o(\lambda_j)$.

Finally, if $x=\Xi_{z_{ij}}(r\theta)$ and $0<r<\frac{d_{ij}}{8}$, then $\frac{r}{2}\leq d_g(x,z_{ij})\leq2r<\frac{d_{ij}}{2}$. Thus $d_g(x,P_j)=d_g(x,z_{ij})$ and the last assertion follows from \eqref{eq:gensel-selection}.
\end{proof}

By Proposition~\ref{prop:uniform-local-input} with $\Lambda_{\mathrm{iso}}=C_g\Lambda$ and $\rho_{\mathrm{iso}}=\frac{d_{ij}}{8}$, \eqref{eq:gensel-tail} holds up to radius $\min\{\frac{d_{ij}}{16},\rho_0\}$, where $\rho_0$ is independent of $i$ and $j$.

\begin{proposition}\label{prop:physical-separation}
There exist constants $c,C>0$ independent of $j$ such that $N_j\leq C$ and
\begin{equation*}
d_g(z_{ij},z_{hj})\geq c\quad\text{if }i\neq h.
\end{equation*}
\end{proposition}
\begin{proof}
Suppose, to the contrary, that along a subsequence
\begin{equation*}
d_j=\min_{i\neq h}d_g(z_{ij},z_{hj})\longrightarrow0.
\end{equation*}
In this proof we label two points at distance $d_j$ by $z_{0j}$ and $z_{1j}$. In conformal normal coordinates at $o=z_{0j}$, let
\begin{equation*}
F_j(y)=f_{0j}(d_jy)+\log d_j,\quad g_j(y)=g_o(d_jy)\quad\text{and}\quad a_{ij}=\frac{\epsilon_{ij}}{d_j}.
\end{equation*}
Under the map $y\mapsto\Xi_o(d_jy)$, the pullbacks of $g_{u_j}$ and $d_j^{-2}g$ are $e^{2F_j}g_j$ and $e^{-2\chi_o(\Xi_o(d_jy))}g_j$, respectively. By \eqref{eq:normal-rescaling-error}, both $g_j$ and $e^{-2\chi_o(\Xi_o(d_j\,\cdot))}g_j$ converge to $g_{\mathrm{euc}}$ in $C^\infty_{\mathrm{loc}}(\mathbb{R}^n)$.

Write $\widetilde z_{ij}=d_j^{-1}\Xi_o^{-1}(z_{ij})$ for the points in this chart. Thus their mutual distances on each fixed ball are at least $1-o(1)$ and $|\widetilde z_{1j}|\to1$. After a rotation and passage to a subsequence, $\widetilde z_{1j}\to e_1$. Since the number of points in each fixed ball is uniformly bounded, by a diagonal argument the rescaled sets converge locally to a closed discrete set $P_\infty$ containing $0$ and $e_1$.

Fix $0<\sigma<\frac{1}{64}$. For $\widetilde z_{ij}\in B_L$, $L>2$, we have $d_j\leq d_{ij}\leq 2Ld_j$ for large $j$. Thus $a_{ij}\leq C_L$ by \eqref{eq:gensel-selection}. If $|y-\widetilde z_{ij}|\leq\sigma$, then for large $j$,
\begin{equation*}
\frac{d_j}{2}|y-\widetilde z_{ij}|\leq\left|\Xi_{z_{ij}}^{-1}\bigl(\Xi_o(d_jy)\bigr)\right|\leq2d_j|y-\widetilde z_{ij}|<\frac{d_{ij}}{16}.
\end{equation*}
Since $\chi_o$ and $\chi_{z_{ij}}$ are uniformly bounded, it follows from \eqref{eq:gensel-tail} that
\begin{equation}\label{eq:gensel-sphere-height}
C^{-1}\frac{a_{ij}}{a_{ij}^2+|y-\widetilde z_{ij}|^2}\leq e^{F_j(y)}\leq C\frac{a_{ij}}{a_{ij}^2+|y-\widetilde z_{ij}|^2}.
\end{equation}

For each compact subset $K$ of $\mathbb{R}^n\setminus P_\infty$, we have $d_g(\Xi_o(d_jK),P_j)\geq c_Kd_j$ for large $j$. Thus \eqref{eq:gensel-selection} and \eqref{eq:local-log} give uniform bounds for $e^{F_j}$ and $|\nabla F_j|$ on $K$. On $\partial B_\sigma(0)$, we have $ca_{0j}\leq e^{F_j}\leq Ca_{0j}$ by \eqref{eq:gensel-sphere-height}. Since $\mathbb{R}^n\setminus P_\infty$ is connected, integrating the gradient bound along a finite chain of balls gives
\begin{equation}\label{eq:separation-harnack}
0<c_K\leq\frac{e^{F_j}}{a_{0j}}\leq C_K\quad\text{on each compact set }K\subset\mathbb{R}^n\setminus P_\infty.
\end{equation}
For $\widetilde z_{ij}\in B_L$, the spheres $\partial B_\sigma(\widetilde z_{ij})$ stay a positive distance from $P_\infty$. Since $a_{ij}\leq C_L$, comparing \eqref{eq:gensel-sphere-height} and \eqref{eq:separation-harnack} on these spheres gives
\begin{equation*}
c_La_{0j}\leq a_{ij}\leq C_La_{0j}\quad\text{if }\widetilde z_{ij}\in B_L.
\end{equation*}

After passing to a subsequence, we may assume that $a_{0j}\to a_\infty\geq0$. If $a_\infty>0$, then \eqref{eq:gensel-sphere-height} and \eqref{eq:separation-harnack} give $|F_j|\leq C_L$ on $B_L$ for every fixed $L>2$. By Lemma~\ref{lem:basic-local}, a subsequence of $F_j$ converges in $C^\infty_{\mathrm{loc}}(\mathbb{R}^n)$ to an admissible solution $F$ of \eqref{eq:f-equation} on $(\mathbb{R}^n,g_{\mathrm{euc}})$. Since $du_j(z_{0j})=du_j(z_{1j})=0$, we have $\nabla F_j(0)=0$ and
\begin{equation*}
\nabla F_j(\widetilde z_{1j})=-\nabla\bigl(\chi_o\circ\Xi_o(d_j\,\cdot)\bigr)(\widetilde z_{1j})=O(d_j^2)
\end{equation*}
by \eqref{eq:normal-rescaling-error}. Thus $\nabla F(0)=\nabla F(e_1)=0$, contradicting Li-Li~\cite[Theorem 1.3 and Remark 1.8]{LL}.

Suppose now that $a_\infty=0$ and set
\begin{equation*}
\widetilde F_j=F_j-\log a_{0j}.
\end{equation*}
By \eqref{eq:local-log} and \eqref{eq:separation-harnack}, up to a subsequence,
\begin{equation*}
e^{\widetilde F_j}\longrightarrow W>0\quad\text{in }C^1_{\mathrm{loc}}(\mathbb{R}^n\setminus P_\infty).
\end{equation*}
By \eqref{eq:gensel-sphere-height} and the bounds for $\frac{a_{ij}}{a_{0j}}$, $W(y)\to\infty$ as $y$ approaches any point of $P_\infty$. At the origin we have the more precise identity
\begin{equation}\label{eq:gensel-exact-mean}
W(y)=A|y|^{-2}\quad\text{for }0<|y|<\sigma
\end{equation}
for some $A>0$. Indeed, fix $0<r_1<r_2<\sigma$. Since $Sa_{0j}<r_1$ for large $j$, we can apply \eqref{eq:gensel-angular} at $z_{0j}$ between $d_jr_1$ and $d_jr_2$. Using the uniform equivalence of $\gamma(d_jr)$ and the round metric, we obtain
\begin{equation*}
\int_{r_1}^{r_2}\left\langle\left|\nabla_{\mathbb{S}}F_j\right|^2\right\rangle\frac{dr}{r}
\leq C\left[\left(\frac{a_{0j}}{r_1}\right)^2+(d_jr_2)^a\right]\longrightarrow0.
\end{equation*}
Since $\nabla_{\mathbb{S}}F_j=\nabla_{\mathbb{S}}\widetilde F_j\longrightarrow\nabla_{\mathbb{S}}\log W$ locally uniformly on $0<|y|<\sigma$, it follows that $W$ is radial there. Letting $j\to\infty$ in \eqref{eq:gensel-slope} at radius $d_jr$ gives $r\partial_r\log W=-2$, proving \eqref{eq:gensel-exact-mean}.

Since $e^{2\widetilde F_j}g_j=a_{0j}^{-2}e^{2F_j}g_j$ has positive scalar curvature, we have
\begin{equation*}
-\frac{4(n-1)}{n-2}\Delta_{g_j}e^{\frac{n-2}{2}\widetilde F_j}+R_{g_j}e^{\frac{n-2}{2}\widetilde F_j}\geq0.
\end{equation*}
Passing to the limit in distributions, we see that
\begin{equation*}
V=W^{\frac{n-2}{2}}-A^{\frac{n-2}{2}}|y|^{2-n}
\end{equation*}
is superharmonic on $\mathbb{R}^n\setminus P_\infty$. By \eqref{eq:gensel-exact-mean}, $V=0$ near $0$. Moreover, $V$ tends to $+\infty$ at every other point of $P_\infty$ and $\liminf_{|y|\to\infty}V(y)\geq0$. Thus if $V$ were negative somewhere, it would attain a negative minimum in $\mathbb{R}^n\setminus P_\infty$. The minimum principle gives $V\geq0$. Since $V=0$ near $0$, the strong minimum principle gives $V\equiv0$. This contradicts the singularity at $e_1$.

Thus $d_g(z_{ij},z_{hj})\geq c>0$ for $i\neq h$. The balls $B_{\frac{c}{3}}^g(z_{ij})$ are disjoint, so $N_j\leq C$.
\end{proof}

We can now apply \eqref{eq:gensel-tail} on balls of a fixed radius at all the selected points. We compare $e^{f_j}$ on their boundaries to estimate the ratios of the heights.

\begin{proposition}\label{prop:peak-comparison}
After passing to a subsequence, there exist distinct points $p_1,\dots,p_N\in M$ such that $N_j=N$ and
\begin{equation*}
z_{ij}\longrightarrow p_i\quad\text{and}\quad\epsilon_{ij}\longrightarrow0\quad\text{for }1\leq i\leq N.
\end{equation*}
There are constants $c,C>0$ independent of $j$ such that
\begin{equation}\label{eq:gensel-height-ratios}
c\leq\frac{\epsilon_{ij}}{\epsilon_{1j}}\leq C\quad\text{for }1\leq i\leq N.
\end{equation}
Moreover, on each compact subset $K$ of $M\setminus\{p_1,\dots,p_N\}$, we have $c_K\epsilon_{1j}\leq e^{f_j}\leq C_K\epsilon_{1j}$ for all sufficiently large $j$.
\end{proposition}
\begin{proof}
By Proposition~\ref{prop:physical-separation} and the compactness of $M$, we may assume that $N_j=N$ and $z_{ij}\to p_i$ for distinct $p_i$. Fix $r_0>0$ sufficiently small. For $x\in\partial B^g_{r_0}(p_i)$, we have $\frac{r_0}{2}\leq d_g(x,z_{ij})\leq 2r_0$ for large $j$. Since $d_{ij}$ is bounded below, \eqref{eq:gensel-tail} gives
\begin{equation}\label{eq:gensel-fixed-boundary}
c\epsilon_{ij}\leq e^{f_j}\leq C\epsilon_{ij}\quad\text{on }\partial B^g_{r_0}(p_i).
\end{equation}
As in the proof of \eqref{eq:separation-harnack}, \eqref{eq:gensel-selection} and \eqref{eq:local-log} give a uniform bound for $|\nabla_g f_j|$ on compact subsets of $M\setminus\{p_1,\dots,p_N\}$. Since the punctured manifold is connected, integrating from $\partial B^g_{r_0}(p_1)$ and using \eqref{eq:gensel-fixed-boundary} gives $c_K\epsilon_{1j}\leq e^{f_j}\leq C_K\epsilon_{1j}$ on $K$. Applying this estimate on the other spheres gives \eqref{eq:gensel-height-ratios}. Since $\epsilon_{1j}\to0$, we have $\epsilon_{ij}\to0$ for every $i$.
\end{proof}

\section{Blow-up analysis}\label{sec:vanishing-limit}
Let $p_1,\dots,p_N$ be as in Proposition~\ref{prop:peak-comparison} and set $P=\{p_1,\dots,p_N\}$. By Proposition~\ref{prop:physical-separation}, we can fix $\rho>0$ such that the estimates in Lemma~\ref{lem:radial-estimate} and Proposition~\ref{prop:uniform-local-input} hold up to radius $2\rho$ at each $z_{ij}$. We choose the frames at $z_{ij}$ to converge to the frame at $p_i$.

Let $H_{k,o}$ denote the term of degree $k$ in the Taylor expansion of $\log g_o$ at $o$.

\begin{corollary}\label{cor:jets}\label{cor:critical-jet-vanishing}\label{cor:flatjet}
If $8\leq n\leq26$, then
\begin{equation}\label{eq:jetrate}\eqalias{eq:vanishing-even}
\|H_{k,z_{ij}}\|^2\leq C\epsilon_{ij}^{\frac{(2J+2)n}{2J+6}-2k} \quad\text{for }2\leq k\leq J.
\end{equation}
In particular, $H_{k,p_i}=0$ for $2\leq k\leq J$. For $5\leq n\leq26$, we have
\begin{equation}\label{eq:flatjet}
\sum_{m=0}^2|x|^m|\nabla^m(g_{p_i}-g_{\mathrm{euc}})|\leq C|x|^{J+1}.
\end{equation}
\end{corollary}
\begin{proof}
Suppose $n\geq8$ and write $\epsilon=\epsilon_{ij}$. Comparing the lower bound $\widehat{\mathcal{H}}\geq-\varrho^n$ from \eqref{eq:radial-H} with \eqref{eq:tail} and using \eqref{eq:critical-sharp}, we obtain for $S\epsilon\leq r\leq2\rho$
\begin{equation}\label{eq:jet-lower}
\frac{c}{2}Q_J(\epsilon)\leq \varrho(r)^{n-4}\bigl(\varrho(r)^4+C_{\mathrm{iso}}r^{2J+2}\bigr)
\leq C\left(\frac{\epsilon}{r}\right)^{n-4}\left[\left(\frac{\epsilon}{r}\right)^4+r^{2J+2}\right].
\end{equation}
Taking $r=\epsilon^{\frac{4}{2J+6}}$ so that $r^{2J+2}=(\frac{\epsilon}{r})^4$, we obtain \eqref{eq:jetrate}. Since $2J\leq n-4<\frac{(2J+2)n}{2J+6}$, by Lemma~\ref{lem:normal-coords} we have $H_{k,p_i}=\lim_{j\to\infty}H_{k,z_{ij}}=0$ for $2\leq k\leq J$. Thus \eqref{eq:flatjet} follows from Taylor's formula. For $5\leq n\leq7$, $J=1$ and \eqref{eq:flatjet} holds in normal coordinates.
\end{proof}

For related local vanishing estimates for the Weyl tensor and its first covariant derivative in the setting of more general fully nonlinear Yamabe equations, see Li-Nguyen~\cite[Theorem 1.3]{LNW}.

In view of Proposition~\ref{prop:peak-comparison}, set
\begin{equation*}
\widetilde{f}_j=f_j-\log\epsilon_{1j}=f_j+f_j(z_{1j})=\frac{4}{n-4}\log\bigl(u_j(z_{1j})u_j\bigr)\quad\text{on }M.
\end{equation*}

\begin{proposition}\label{prop:finite-pole-limit}
After passing to a subsequence, there exists a positive function $w\in C^{1,1}_{\mathrm{loc}}(M\setminus P)$ such that
\begin{equation*}
e^{\widetilde{f}_j}\longrightarrow w \quad\text{in }C^{1,\alpha}_{\mathrm{loc}}(M\setminus P)\quad\text{and}\quad e^{\widetilde{f}_j}\rightharpoonup^*w\quad\text{in }W^{2,\infty}_{\mathrm{loc}}(M\setminus P)
\end{equation*}
for every $0<\alpha<1$. The metric $H=w^2g$ satisfies
\begin{equation}\label{eq:gensel-normalized-equation}
H^{-1}A_H\in\overline{\Gamma_2^+}\quad\text{and}\quad \sigma_2(H^{-1}A_H)=0 \quad\text{a.e. on }M\setminus P.
\end{equation}
\end{proposition}
\begin{proof}
By Proposition~\ref{prop:peak-comparison} and \eqref{eq:local-log}, we have $\|\widetilde{f}_j\|_{W^{2,\infty}(K)}\leq C_K$ for each $K\Subset M\setminus P$. The asserted convergence follows by a diagonal argument.

Let $\widetilde{f}=\log w$. By \eqref{eq:f-equation} and \eqref{eq:conformal}, we have
\begin{equation*}
\sigma_2\left(g^{-1}\left(A_g-\nabla_g^2\widetilde{f}_j+d\widetilde{f}_j\otimes d\widetilde{f}_j-\frac{1}{2}|d\widetilde{f}_j|_g^2g\right)\right) =\frac{n(n-1)}{8}\epsilon_{1j}^4e^{4\widetilde{f}_j}\longrightarrow0
\end{equation*}
locally uniformly on $M\setminus P$. To pass to the limit in the quadratic term in $\nabla_g^2\widetilde{f}_j$, we use the Ricci identity
\begin{equation}\label{eq:hessian-null}
2\sigma_2(g^{-1}\nabla_g^2\widetilde{f}_j)=\operatorname{div}_g\left((\Delta_g\widetilde{f}_j)\nabla_g\widetilde{f}_j-\frac{1}{2}\nabla_g|d\widetilde{f}_j|_g^2\right)+\operatorname{Ric}_g(\nabla_g\widetilde{f}_j,\nabla_g\widetilde{f}_j).
\end{equation}
Since $\nabla_g\widetilde{f}_j\to\nabla_g\widetilde{f}$ locally uniformly and $\nabla_g^2\widetilde{f}_j\rightharpoonup^*\nabla_g^2\widetilde{f}$ locally in $L^\infty$, we can pass to the limit in \eqref{eq:hessian-null} in the sense of distributions. By smooth approximation in $W^{2,2}_{\mathrm{loc}}$, the same identity holds for $\widetilde{f}$. Thus
\begin{equation*}
\sigma_2(g^{-1}\nabla_g^2\widetilde{f}_j)\longrightarrow \sigma_2(g^{-1}\nabla_g^2\widetilde{f})\quad\text{in distributions}.
\end{equation*}
The coefficients of the terms linear in $\nabla_g^2\widetilde{f}_j$ converge locally uniformly. Hence $\sigma_2(g^{-1}A_H)=0$ almost everywhere.

By \eqref{eq:conformal}, $\operatorname{tr}_g A_{e^{2\widetilde{f}_j}g}\rightharpoonup^*\operatorname{tr}_g A_H$ locally in $L^\infty$. Since $e^{2\widetilde{f}_j}g$ is admissible, $J_H=w^{-2}\operatorname{tr}_g A_H\geq0$. Thus $J_H=|A_H|_H$ almost everywhere, proving \eqref{eq:gensel-normalized-equation}.
\end{proof}

In conformal normal coordinates at $p_i$, let
\begin{equation*}
w_i=(e^{-\chi_{p_i}}w)\circ\Xi_{p_i},\quad \Xi_{p_i}^*H=w_i^2g_{p_i}.
\end{equation*}

Since $H_{k,p_i}=0$ for $2\leq k\leq J$, the contribution of $Q_J(r)$ to $\mathcal{K}(r)$ tends to zero as $z_{ij}\to p_i$.

\begin{proposition}\label{prop:positive-end-strengths}\label{prop:improved-end-data}
For each $p_i$, there exists $c_i>0$ such that
\begin{equation}\label{eq:mean}\eqalias{eq:gensel-end-mean}
\left|\langle\log w_i\rangle(r)-\log c_i+2\log r\right|\leq Cr^{J+1}\quad\text{for }0<r<\rho
\end{equation}
and
\begin{equation}\label{eq:gensel-end-uniform}
\sup_{\theta\in\mathbb{S}^{n-1}}\left|\frac{r^2w_i(r\theta)}{c_i}-1\right| \longrightarrow0\quad\text{as }r\downarrow0.
\end{equation}
Moreover, for $0<r<\rho$, we have
\begin{equation}\label{eq:gensel-end-bounds}
c\leq r^2w_i\leq C,\quad |\nabla w_i|\leq Cr^{-3}\quad\text{and}\quad |\nabla^2w_i|\leq Cr^{-4}\quad\text{a.e.}
\end{equation}
\end{proposition}
\begin{proof}
By Proposition~\ref{prop:finite-pole-limit} and the smooth dependence of the conformal normal coordinates on the center, we have
\begin{equation*}
\frac{e^{f_{ij}}}{\epsilon_{1j}}=e^{\widetilde{f}_j-\chi_{z_{ij}}}\circ\Xi_{z_{ij}}\longrightarrow w_i\quad\text{in }C^1_{\mathrm{loc}}(B_{2\rho}\setminus\{0\}).
\end{equation*}
Fix $0<r<\rho$ and take $f=f_{ij}$ in \eqref{eq:radial-variables}. Since $p(r)\geq p_0>0$ for all sufficiently large $j$, by \eqref{eq:critical-small-b} we have
\begin{equation*}
\begin{aligned}
&\left|\partial_{\log r}\left(\langle f_{ij}\rangle-\log\epsilon_{1j}+2\log r\right)\right|\\
= &|1-p(r)|\leq2(\beta(r)+\mathcal{K}(r))+2\mathcal{K}(r)\\
\leq &2K_0\sum_{k=2}^Jr^{2k}\|H_{k,z_{ij}}\|^2+C\left(\frac{\epsilon_{ij}}{r}\right)^2+Cr^{J+1}.
\end{aligned}
\end{equation*}
Letting $j\to\infty$ and using Corollary~\ref{cor:jets}, we obtain
\begin{equation*}
\left|\partial_{\log r}\bigl(\langle\log w_i\rangle+2\log r\bigr)\right|\leq Cr^{J+1}.
\end{equation*}
Hence $\log c_i=\lim_{r\downarrow0}(\langle\log w_i\rangle(r)+2\log r)$ exists. Integrating from $0$ to $r$ gives \eqref{eq:mean}.

By \eqref{eq:gensel-tail}, \eqref{eq:gensel-height-ratios} and \eqref{eq:grad}, on $\{\frac{r}{2}\leq|x|\leq2r\}$ we have
\begin{equation*}
c\leq r^2\frac{e^{f_{ij}}}{\epsilon_{1j}}\leq C\quad\text{and}\quad r|\nabla f_{ij}|+r^2|\nabla^2 f_{ij}|\leq C
\end{equation*}
for all sufficiently large $j$. Passing to the limit on this annulus, with $\nabla^2 f_{ij}\rightharpoonup^*\nabla^2\log w_i$ in $L^\infty$, we obtain \eqref{eq:gensel-end-bounds}.

To prove \eqref{eq:gensel-end-uniform}, we apply \eqref{eq:gensel-angular} between $\frac{r}{2}$ and $2r$. Letting $j\to\infty$ and applying the Poincar\'e inequality on each sphere, we obtain after rescaling
\begin{equation*}
\int_{\frac{1}{2}}^2\left\langle\left|\log w_i(rs\theta)-\langle\log w_i\rangle(rs)\right|^2\right\rangle\frac{ds}{s}\leq Cr^a,
\end{equation*}
where $a$ is as in \eqref{eq:gensel-slope}. By \eqref{eq:gensel-end-bounds}, the difference in the integrand is uniformly Lipschitz in $(s,\theta)$. Hence it tends uniformly to zero as $r\downarrow0$. Taking $s=1$ and using \eqref{eq:mean}, we obtain \eqref{eq:gensel-end-uniform}.
\end{proof}

\section{Global rigidity}\label{sec:weak-end-module}
By \eqref{eq:gensel-normalized-equation}, $J_H\geq|A_H|_H$ almost everywhere on $M\setminus P$. To show that $H$ is Ricci-flat, it suffices to prove $J_H=0$. We first use the strict admissibility of $g$ to bound a positive multiple of $J_H$ by a divergence.

\begin{proposition}\label{prop:weighted-polarization}
Let $g$ be smooth and $H=w^2g$ for a positive function $w\in C^{1,1}_{\mathrm{loc}}(M\setminus P)$. Set $\widetilde{f}=\log w$, $T=T_1(A_H)=J_H\,H-A_H$ and
\begin{equation*}
V=w^{-\frac{n-4}{4}}\bigl(T(\nabla_H\widetilde{f},\cdot)\bigr)^{\sharp_H}.
\end{equation*}
Then
\begin{equation}\label{eq:weighted-polarization}
\begin{aligned}
\operatorname{div}_H V=w^{-\frac{n-4}{4}}\bigg[&T\cdot A_g-2\sigma_2(H^{-1}A_H)\\
&+\frac{1}{4}\bigl((n-2)J_H\,H+nA_H\bigr)(\nabla_H\widetilde{f},\nabla_H\widetilde{f})\bigg]
\end{aligned}
\end{equation}
in the sense of distributions, where $T\cdot A_g=\langle T,A_g\rangle_H$. If $g$ is strictly admissible on the closed manifold $M$ and $H$ satisfies \eqref{eq:gensel-normalized-equation}, then
\begin{equation}\label{eq:polarization-positive-density}
\operatorname{div}_H V\geq\delta_g w^{-\frac{n-4}{4}-2}J_H\geq0 \quad\text{a.e. on }M\setminus P,
\end{equation}
where $\delta_g=\min_M(J_g-|A_g|_g)>0$.
\end{proposition}
\begin{proof}
Suppose first that $w$ is smooth. By the contracted Bianchi identity, $\operatorname{div}_H T=0$. Since $g=e^{-2\widetilde{f}}H$, we have
\begin{equation*}
A_g=A_H+\nabla_H^2\widetilde{f}+d\widetilde{f}\otimes d\widetilde{f}-\frac{1}{2}|d\widetilde{f}|_H^2H.
\end{equation*}
Using $d(w^{-\frac{n-4}{4}})=-\frac{n-4}{4}w^{-\frac{n-4}{4}}d\widetilde{f}$ and $\operatorname{tr}_HT=(n-1)J_H$, we obtain
\begin{equation*}
\begin{aligned}
&w^{\frac{n-4}{4}}\operatorname{div}_H V\\
= &T\cdot \nabla_H^2\widetilde{f}-\frac{n-4}{4}T(\nabla_H\widetilde{f},\nabla_H\widetilde{f})\\
= &T\cdot A_g-T\cdot A_H-\frac{n}{4}T(\nabla_H\widetilde{f},\nabla_H\widetilde{f})+\frac{n-1}{2}J_H|d\widetilde{f}|_H^2.
\end{aligned}
\end{equation*}
Substituting $T=J_H\,H-A_H$ and $T\cdot A_H=J_H^2-|A_H|_H^2=2\sigma_2(H^{-1}A_H)$ gives \eqref{eq:weighted-polarization}.

For $w\in C^{1,1}_{\mathrm{loc}}(M\setminus P)$, take smooth positive functions $w_k$ such that
\begin{equation*}
w_k\to w\quad\text{in }C^1_{\mathrm{loc}}\cap W^{2,2}_{\mathrm{loc}}\quad\text{and}\quad A_{w_k^2g}\to A_H\quad\text{in }L^2_{\mathrm{loc}}.
\end{equation*}
Testing \eqref{eq:weighted-polarization} for $w_k$ against $\varphi\in C_c^\infty(M\setminus P)$ and integrating by parts with respect to $w_k^2g$, we can let $k\to\infty$ since all the integrands converge in $L^1_{\mathrm{loc}}$.

Suppose now that \eqref{eq:gensel-normalized-equation} holds. For each eigenvalue $\lambda$ of $H^{-1}A_H$, we have
\begin{equation*}
\lambda^2+\frac{(J_H-\lambda)^2}{n-1}\leq|A_H|_H^2\leq J_H^2.
\end{equation*}
It follows that $-\frac{n-2}{n}J_H\leq\lambda\leq J_H$. In particular,
\begin{equation*}
T\geq0\quad\text{and}\quad (n-2)J_H\,H+nA_H\geq0.
\end{equation*}
Since $J_H\geq|A_H|_H$, we also have
\begin{equation*}
\begin{aligned}
T\cdot A_g&=J_H\operatorname{tr}_HA_g-\langle A_H,A_g\rangle_H\geq J_H(\operatorname{tr}_HA_g-|A_g|_H)\\
&=w^{-2}J_H(J_g-|A_g|_g)\geq\delta_g w^{-2}J_H.
\end{aligned}
\end{equation*}
This proves \eqref{eq:polarization-positive-density} since $\sigma_2(H^{-1}A_H)=0$ almost everywhere.
\end{proof}

To integrate \eqref{eq:polarization-positive-density} on $M\setminus P$, we need to estimate $V$ near each $p_i$. Since $|T|_H\leq CJ_H$, we first estimate the integral of $J_H$ over annuli after inversion at $p_i$.

\begin{lemma}\label{lem:annular-trace}
Let $h=e^{2v}b$ on an exterior region in $\mathbb{R}^n$, where $b$ is a smooth metric and $v$ is a bounded locally $C^{1,1}$ function. Suppose that $J_h\geq0$ almost everywhere and that for some $s>0$,
\begin{equation*}
\sum_{m=0}^2 R^m|\nabla^m(b-g_{\mathrm{euc}})|\leq CR^{-s}\quad\text{and}\quad|\langle v\rangle(R)|\leq CR^{-s}
\end{equation*}
for all sufficiently large $R=|y|$. Then
\begin{equation}\label{eq:annular-trace}
\int_{R<|y|<2R}J_h\,dv_h\leq CR^{n-s-2}
\end{equation}
for all sufficiently large $R$.
\end{lemma}
\begin{proof}
By \eqref{eq:conformal},
\begin{equation*}
0\leq e^{2v}J_h=J_b-\Delta_bv-\frac{n-2}{2}|dv|_b^2.
\end{equation*}
Choose a nonnegative radial cutoff function $\zeta_R$ supported in $\{\frac{R}{2}<|y|<4R\}$ such that $\zeta_R=1$ on $\{R<|y|<2R\}$ and $|\nabla^k\zeta_R|\leq CR^{-k}$ for $0\leq k\leq2$. Integrating by parts, we obtain
\begin{equation*}
\int\zeta_Re^{2v}J_h\,dv_b\leq\int\zeta_RJ_b\,dv_b-\int v\Delta_b\zeta_R\,dv_b.
\end{equation*}
On the support of $\zeta_R$, the assumption on $b$ implies
\begin{equation*}
|J_b|+\left|\sqrt{\det b}\,\Delta_b\zeta_R-\Delta_{\mathrm{euc}}\zeta_R\right|\leq CR^{-s-2}.
\end{equation*}
Since $v$ is bounded and $\Delta_{\mathrm{euc}}\zeta_R$ is radial, we obtain
\begin{equation*}
\begin{aligned}
\int\zeta_Re^{2v}J_h\,dv_b
&\leq CR^{n-s-2}+\left|\int v\Delta_{\mathrm{euc}}\zeta_R\,dy\right|\\
&\leq CR^{n-s-2}+CR^{n-2}\sup_{\frac{R}{2}<r<4R}|\langle v\rangle(r)|\leq CR^{n-s-2}.
\end{aligned}
\end{equation*}
Since $dv_h=e^{nv}dv_b$ and $v$ is bounded, this proves \eqref{eq:annular-trace}.
\end{proof}

Let $g$ be a smooth strictly admissible metric on the closed connected manifold $M$ and $P=\{p_1,\dots,p_N\}$ a nonempty finite subset of $M$. Suppose that $w\in C^{1,1}_{\mathrm{loc}}(M\setminus P)$ is positive and $H=w^2g$ satisfies \eqref{eq:gensel-normalized-equation}. Let $T$ and $V$ be as in Proposition~\ref{prop:weighted-polarization}.

\begin{proposition}\label{prop:zero-polarization-flux}
Near each $p_i$, write $H=w_i^2g_i$ with $g_i=e^{2\chi_i}g$ and $w_i=e^{-\chi_i}w$ in local coordinates centered at $p_i$, where $\chi_i$ is smooth. Let $r=|x|$. Assume that for each $i$ there exist $s_i>\frac{n-4}{2}$ and $c_i>0$ such that
\begin{equation}\label{eq:polarization-end-data}
\sum_{m=0}^2r^m|\nabla^m(g_i-g_{\mathrm{euc}})|\leq Cr^{s_i} \quad\text{and}\quad |\langle\log w_i\rangle-\log c_i+2\log r|\leq Cr^{s_i}
\end{equation}
for all sufficiently small $r>0$. If in addition
\begin{equation*}
c\leq r^2w_i\leq C\quad\text{and}\quad |\nabla \log w_i|\leq\frac{C}{r},
\end{equation*}
then
\begin{equation}\label{eq:zero-total-polarization}
\int_{M\setminus P}\operatorname{div}_H V\,dv_H=0.
\end{equation}
\end{proposition}
\begin{proof}
Fix $i$ and set $y_i=\frac{c_i x}{|x|^2}$. Let $x=\Phi_i(y_i)=\frac{c_i y_i}{|y_i|^2}$, so that $r=|\Phi_i(y_i)|=\frac{c_i}{|y_i|}$. Then
\begin{equation*}
\Phi_i^*H=e^{2v}b,\qquad v(y_i)=\log\frac{r^2w_i(\Phi_i(y_i))}{c_i},\qquad b=\frac{c_i^2}{r^4}\Phi_i^*g_i.
\end{equation*}
Since $\Phi_i^*g_{\mathrm{euc}}=\frac{r^4}{c_i^2}g_{\mathrm{euc}}$, it follows from \eqref{eq:polarization-end-data} that
\begin{equation*}
\sum_{m=0}^2R^m|\nabla_{y_i}^m(b-g_{\mathrm{euc}})|\leq CR^{-s_i}\quad\text{and}\quad |\langle v\rangle(R)|\leq CR^{-s_i}\quad\text{for }R=|y_i|.
\end{equation*}
Moreover, $v$ is bounded since $c\leq r^2w_i\leq C$. By Lemma~\ref{lem:annular-trace},
\begin{equation}\label{eq:finite-end-trace}
\int_{R<|y_i|<2R}J_H\,dv_H\leq CR^{n-s_i-2}.
\end{equation}

On $\{R<|y_i|<2R\}$, we have
\begin{equation*}
w^{-\frac{n-4}{4}}\leq CR^{-\frac{n-4}{2}}\quad\text{and}\quad |d\log w|_H=w_i^{-1}|d\chi_i+d\log w_i|_{g_i}\leq\frac{C}{R}.
\end{equation*}
Since $|T|_H\leq CJ_H$, it follows that $|V|_H\leq CR^{-\frac{n-2}{2}}J_H$. The metric $H$ is uniformly equivalent to $g_{\mathrm{euc}}$ in the coordinates $y_i$. Thus we can choose $\eta_R\in C_c^\infty(M\setminus P)$ with $0\leq\eta_R\leq1$ and $|d\eta_R|_H\leq\frac{C}{R}$ such that
\begin{equation*}
\eta_R=1\quad\text{on }(M\setminus P)\setminus\bigcup_{i=1}^N\{|y_i|>R\} \quad\text{and}\quad \eta_R=0\quad\text{on }\bigcup_{i=1}^N\{|y_i|>2R\}.
\end{equation*}
By \eqref{eq:polarization-positive-density} and \eqref{eq:finite-end-trace}, we have
\begin{equation*}
\begin{aligned}
0\leq &\int_{M\setminus P}\eta_R\operatorname{div}_HV\,dv_H\\
= &-\int_{M\setminus P}\langle V,\nabla_H\eta_R\rangle_H\,dv_H\\
\leq &CR^{-\frac{n}{2}}\sum_{i=1}^N\int_{R<|y_i|<2R}J_H\,dv_H\\
\leq &C\sum_{i=1}^N R^{\frac{n-4}{2}-s_i}\longrightarrow0
\end{aligned}
\end{equation*}
since $s_i>\frac{n-4}{2}$ for each $i$. As $\eta_R\to1$ pointwise and $\operatorname{div}_H V\geq0$, \eqref{eq:zero-total-polarization} follows from Fatou's lemma.
\end{proof}

For the volume comparison argument we follow~\cite[Sections 7.5--7.6]{GV} and~\cite[Section 3, Step 6]{LN}.

\begin{proposition}\label{prop:general-global-close}
Suppose that \eqref{eq:zero-total-polarization} holds and that, after inversion and a constant dilation of the conformal normal coordinates at each $p_i$, the resulting coordinates $y_i$ cover $\{|y_i|>R_0\}$ and satisfy
\begin{equation*}
\lim_{R\to\infty}\sup_{|y_i|\geq R}\max_{a,b}|H_{ab}(y_i)-\delta_{ab}|=0.
\end{equation*}
Then $N=1$, $(M\setminus P,H)$ is isometric to $(\mathbb{R}^n,g_{\mathrm{euc}})$ and $(M,[g])$ is conformally diffeomorphic to the round sphere.
\end{proposition}
\begin{proof}
By \eqref{eq:polarization-positive-density} and \eqref{eq:zero-total-polarization}, we have $\operatorname{div}_H V=0$ and hence $|A_H|_H\leq J_H=0$ almost everywhere. Since $R_H=2(n-1)J_H=0$, the function $v=w^{\frac{n-2}{2}}$ satisfies
\begin{equation*}
-\frac{4(n-1)}{n-2}\Delta_gv+R_gv=0 \quad\text{in }\mathcal{D}'(M\setminus P).
\end{equation*}
By elliptic regularity~\cite[Chapters 6 and 8]{GT}, $v$ and hence $H$ are smooth on $M\setminus P$. Thus $\operatorname{Ric}_H=(n-2)A_H+J_H\,H=0$ on $M\setminus P$.

Fix $o\in M\setminus P$ and $0<\eta<1$. For $R_0$ sufficiently large, $(1-\eta)g_{\mathrm{euc}}\leq H\leq(1+\eta)g_{\mathrm{euc}}$ on each end for $|y_i|\geq R_0$. Joining $o$ to the sphere $|y_i|=R_0$ and then taking a radial segment, we have $d_H(o,y_i)\leq C_\eta+\sqrt{1+\eta}\,|y_i|$. The part of any curve from $o$ to $y_i$ after its last intersection with this sphere has length at least $\sqrt{1-\eta}(|y_i|-R_0)$. Since $\eta$ is arbitrary, we obtain
\begin{equation}\label{eq:rigidity-end-comparison}
d_H(o,y_i)=(1+o(1))|y_i|\quad\text{and}\quad dv_H=(1+o(1))\,dy_i
\end{equation}
uniformly as $|y_i|\to\infty$. In particular, $(M\setminus P,H)$ is complete and the volume of $B_R^H(o)$ in each end is $(1+o(1))\omega_n R^n$, where $\omega_n$ is the volume of the Euclidean unit ball. By Bishop-Gromov volume comparison~\cite{Chavel},
\begin{equation*}
N=\lim_{R\to\infty}\frac{\operatorname{Vol}_H(B_R^H(o))}{\omega_n R^n}\leq\lim_{R\downarrow0}\frac{\operatorname{Vol}_H(B_R^H(o))}{\omega_n R^n}=1.
\end{equation*}
Since $N\geq1$ and the volume ratio is nonincreasing, $N=1$ and the ratio is identically one. By the equality case, $(M\setminus P,H)$ is isometric to $(\mathbb{R}^n,g_{\mathrm{euc}})$.

Since $H=w^2g$ is flat, the Weyl tensor of $g$ vanishes on $M\setminus P$ and hence on $M$ by continuity. Thus $g$ is locally conformally flat. Moreover, $\pi_1(M)=\pi_1(M\setminus P)=0$ since $n\geq5$. By Kuiper's theorem~\cite{Kuiper}, $(M,[g])$ is conformally diffeomorphic to the round sphere.
\end{proof}

\begin{remark}\label{rem:zero-polarization-mass}
Under the asymptotic assumption of Proposition~\ref{prop:general-global-close}, the integral in \eqref{eq:zero-total-polarization} vanishes if and only if $(M\setminus P,H)$ is isometric to $\mathbb{R}^n$. Indeed, if $H$ is flat, then $T=0$. This rigidity property plays the role of the positive mass theorem in our compactness argument.
\end{remark}

\begin{proof}[Proof of Theorem~\ref{thm:full-range}]
Suppose that $u_j$ are positive solutions of \eqref{eq:main} with $\max_Mu_j\to\infty$. By Propositions~\ref{prop:peak-comparison} and~\ref{prop:finite-pole-limit}, after passing to a subsequence we obtain a nonempty finite set $P=\{p_1,\dots,p_N\}$ and a positive function $w\in C^{1,1}_{\mathrm{loc}}(M\setminus P)$ such that $H=w^2g$ satisfies \eqref{eq:gensel-normalized-equation}.

In conformal normal coordinates at each $p_i$, \eqref{eq:flatjet} and \eqref{eq:mean} give \eqref{eq:polarization-end-data} with $s_i=J+1>\frac{n-4}{2}$. Together with \eqref{eq:gensel-end-bounds}, this verifies the hypotheses of Proposition~\ref{prop:zero-polarization-flux} and yields \eqref{eq:zero-total-polarization}. Moreover, by \eqref{eq:gensel-end-uniform}, $r^2w_i\to c_i$ uniformly as $r\downarrow0$. Thus in the coordinates $y_i=\frac{c_i x}{r^2}$ we have $H=g_{\mathrm{euc}}+o(1)$ as $|y_i|\to\infty$. By Proposition~\ref{prop:general-global-close}, $(M,[g])$ is conformally diffeomorphic to the round sphere, a contradiction.

Thus $\max_Mu\leq C$. The estimates and compactness follow from Lemma~\ref{lem:height-reduction}.
\end{proof}

\appendix

\section{The Pohozaev quadratic form}\label{sec:qa-all-sectors}
We prove the negative definiteness in Lemma~\ref{lem:effective-negative} by decomposing each $H_j$ satisfying \eqref{eq:normal-tensors} into tensor harmonics. By Lemma~\ref{lem:scalar-mixed}, only the trace-free Hessians contribute to the mixed term in \eqref{eq:ac-exact-Schur}.

\subsection{Spherical harmonic decomposition}
We write $x=r\theta$ for the rescaled variable $y=s\theta$ of Sections~\ref{sec:linear-bubble} and~\ref{sec:general-actual-core}. Let $\sigma$ be the round metric on $\mathbb{S}^{n-1}$ and $\lambda=\ell(\ell+n-2)$.

\begin{lemma}\label{lem:harmonic-decomp}
Let $H$ be a symmetric homogeneous polynomial tensor of degree $j\geq2$ satisfying $H(x)x=0$ and $\operatorname{tr}H=0$. Then $H$ is a linear combination of tensors $r^jh(\theta)$ of the following three types, with $\ell\geq2$. The three types are mutually orthogonal on $\mathbb{S}^{n-1}$, as are different degrees $\ell$ within each type.
\begin{itemize}
\item $h$ is the restriction of a tangential transverse-traceless homogeneous harmonic polynomial tensor of degree $\ell$ and $j=\ell,\ell+2,\dots$.
\item $h=\mathcal{L}_X\sigma$, where $X$ is a divergence-free tangential vector field whose components are spherical harmonics of degree $\ell$. Then $j=\ell+1,\ell+3,\dots$ and
\begin{equation*}
\operatorname{div}_{\mathbb{S}}h=-(\ell-1)(\ell+n-1)X\quad\text{and}\quad \langle|h|^2\rangle=2(\ell-1)(\ell+n-1)\langle|X|^2\rangle.
\end{equation*}
\item For a spherical harmonic $Y$ satisfying $-\Delta_{\mathbb{S}}Y=\lambda Y$ and $\langle Y^2\rangle=1$, let
\begin{equation*}
h=\frac{\nabla^2_{\mathbb{S}}Y+\frac{\lambda}{n-1}Y\sigma}{\sqrt{K}},\quad K=\frac{(n-2)\lambda(\lambda-n+1)}{n-1}.
\end{equation*}
Then $j=\ell+2,\ell+4,\dots$ and
\begin{equation*}
\langle|h|^2\rangle=1,\quad \operatorname{div}_{\mathbb{S}}h=-\frac{\sqrt{K}}{\lambda}\nabla_{\mathbb{S}}Y, \quad\operatorname{div}_{\mathbb{S}}\operatorname{div}_{\mathbb{S}}h=\sqrt{K}\,Y.
\end{equation*}
\end{itemize}
\end{lemma}
\begin{proof}
For $X$ in the second case, the Gauss formula on $\mathbb{S}^{n-1}$ gives $\nabla^a\nabla_a X=(1-\lambda)X$, since the Euclidean components have eigenvalue $\lambda$. Commuting covariant derivatives gives
\begin{equation*}
\operatorname{div}_{\mathbb S}\mathcal L_X\sigma=(n-1-\lambda)X,\qquad
\operatorname{div}_{\mathbb S}\nabla_{\mathbb S}^2Y=(n-2-\lambda)\nabla_{\mathbb S}Y.
\end{equation*}
The formulas for the norms follow by integration by parts.

Let $v=\operatorname{div}H$. Since $H(x)x=0$ and $\operatorname{tr}H=0$, we have $v\cdot x=0$ and
\begin{equation*}
\operatorname{div}v=r^{j-2}\operatorname{div}_{\mathbb{S}}\operatorname{div}_{\mathbb{S}}(H|_{\mathbb{S}^{n-1}}).
\end{equation*}
Since $\operatorname{div}v$ is homogeneous of degree $j-2$, its spherical harmonics have degree $\ell\leq j-2$ with $j-\ell$ even. For $\ell=0,1$, we have
\begin{equation*}
\langle(\operatorname{div}v)Y_\ell\rangle=\frac{1}{r^2}\langle H\cdot \nabla^2_{\mathbb{S}}Y_\ell\rangle=0.
\end{equation*}

For $\ell\geq2$, let $P_\ell=r^\ell Y_\ell$. Identifying $\sigma$ with the orthogonal projection $I-r^{-2}x\otimes x$, we have
\begin{equation*}
r^{\ell+2}\left(\nabla^2_{\mathbb{S}}Y_\ell+\frac{\lambda}{n-1}Y_\ell\sigma\right)
=(r^2\sigma)(\nabla^2P_\ell)(r^2\sigma)+\left(\frac{\lambda}{n-1}-\ell\right)P_\ell r^2\sigma.
\end{equation*}
Multiplying by $r^{j-\ell-2}$ gives a homogeneous polynomial tensor of degree $j$. Since
\begin{equation*}
\operatorname{div}\operatorname{div}\left[r^j\left(\nabla^2_{\mathbb{S}}Y_\ell+\frac{\lambda}{n-1}Y_\ell\sigma\right)\right]=Kr^{j-2}Y_\ell,
\end{equation*}
we can subtract a linear combination of these tensors from $H$ so that the remainder has zero double divergence. We still denote the remainder by $H$ and its divergence by $v$.

By $\Delta(x\cdot v)=x\cdot\Delta v+2\operatorname{div}v$, each $\Delta^k v$ is tangential and divergence free. If $\Delta^k v$ is the last nonzero iterate, the term of lowest harmonic degree in the decomposition of $v$~\cite[Theorem 5.7]{ABR} is a multiple of $r^{2k}\Delta^k v$. Subtracting it preserves tangentiality and zero divergence. Repeating the argument gives both properties for every summand. A constant tangential field vanishes. A tangential vector harmonic $X$ of degree one is a Killing field. Hence on the unit sphere,
\begin{equation*}
\langle v\cdot X\rangle=-\frac{1}{2}\langle H\cdot \mathcal{L}_X\sigma\rangle=0.
\end{equation*}
For each vector harmonic of degree $\ell\geq2$ in $v$, let $X$ denote its homogeneous harmonic extension. We have
\begin{equation*}
r^j\mathcal{L}_{X|_{\mathbb{S}^{n-1}}}\sigma=r^{j-\ell-1}\left[r^2(\nabla X+\nabla X^T)-(\ell-1)(x\otimes X+X\otimes x)\right].
\end{equation*}
Since $\operatorname{div}_{\mathbb{S}}(\mathcal{L}_X\sigma)=-(\ell-1)(\ell+n-1)X$ on the unit sphere, subtracting suitable multiples of these tensors gives $\operatorname{div}H=0$.

Now $(\Delta H)x=-2\operatorname{div}H=0$. Applying the same argument to the components of $H$ gives a decomposition into tangential transverse-traceless harmonics. If $H$ is constant or linear, $H(x)x=0$ implies $H=0$. This gives the stated ranges of $j$ and $\ell$. Orthogonality follows by integration by parts and the orthogonality of spherical harmonics of different degrees~\cite[Proposition 5.9]{ABR}.
\end{proof}

\subsection{Quadratic curvature variation}\label{sec:angular-variation}
To compute $\mathcal{Q}_S^{\mathrm{pure}}(B)$ we first find the spherical mean of $\mathcal{E}_2(B)$. Let $t=\log r$ as in Section~\ref{sec:linear-bubble}. Since $B(x)x=0$, we have $\exp(\tau B)=r^2g_\tau$, where
\begin{equation*}
g_\tau=dt^2+e^{\tau B}\sigma.
\end{equation*}
Here we regard $B$ as a $\sigma$-symmetric endomorphism on each slice. For $f=f(t)$, let $\mathcal{R}_\tau=g_\tau^{-1}\operatorname{Ric}_{e^{2f}g_\tau}$. By the definition of the Schouten tensor,
\begin{equation*}
\sigma_2\bigl(g_\tau^{-1}A_{e^{2f}g_\tau}\bigr)
=\frac{1}{2(n-2)^2}\left(\frac{n}{4(n-1)}(\operatorname{tr}\mathcal{R}_\tau)^2-\operatorname{tr}(\mathcal{R}_\tau^2)\right).
\end{equation*}
If $f=\log\varrho_*(r)$, then $e^{2f}g_\tau=e^{2F_*(r)}\exp(\tau B)$ and $\mathcal{R}_0=(n-1)\varrho_*(r)^2 I$. Let $\xi=\frac{r^2}{r^2+4}$, so that $\varrho_*(r)^2=4\xi(1-\xi)$. By \eqref{eq:positive-target-equation}, the coefficient of $\tau^2$ in the above identity gives
\begin{equation}\label{eq:scalar-Schouten}
r^4\mathcal{E}_2(B)
=\frac{\xi(1-\xi)}{2}\operatorname{tr}\ddot{\mathcal{R}}
+\frac{1}{2(n-2)^2}\left(\frac{n}{4(n-1)}(\operatorname{tr}\dot{\mathcal{R}})^2-|\dot{\mathcal{R}}|^2\right),
\end{equation}
where a dot denotes differentiation in $\tau$ at $\tau=0$. Since $\mathcal R_\tau$ is self-adjoint with respect to $g_\tau$ and $\mathcal R_0$ is a multiple of the identity, $\dot{\mathcal R}$ is self-adjoint with respect to $g_0$. Thus it suffices to compute $\dot{\mathcal R}$ and $\langle\operatorname{tr}\ddot{\mathcal R}\rangle$. We do this for a general radial function $f$.

Since $\operatorname{tr}B=0$, the volume form of $e^{\tau B}\sigma$ is independent of $\tau$. The shape operator of each slice has trace zero and is given by
\begin{equation*}
\frac{1}{2}e^{-\tau B}\partial_t e^{\tau B}=\frac{\tau}{2}B_t+O(\tau^2).
\end{equation*}

Let $T$ denote tangential indices. By the Gauss-Codazzi equations, the first variations of the $tt$, $tT$ and $TT$ components of $\operatorname{Ric}_{g_\tau}$ are
\begin{equation*}
0,\qquad \frac{1}{2}\operatorname{div}_{\mathbb S}B_t,\qquad D\operatorname{Ric}_\sigma[B]-\frac{1}{2}B_{tt},
\end{equation*}
respectively. Raising one tangential index gives the additional term $-(n-2)B$. Since $\Delta_{g_\tau}f=f_{tt}$ and the tangential Hessian of $f$ with one index raised is $f_t$ times the shape operator, the conformal change of the Ricci tensor gives
\begin{equation}\label{eq:polar-ricci}
\begin{aligned}
\dot{\mathcal{R}}_{tt}&=0,\qquad
\dot{\mathcal{R}}_{tT}=\frac{1}{2}\operatorname{div}_{\mathbb S}B_t,\\
\dot{\mathcal{R}}_{TT}&=D\operatorname{Ric}_\sigma[B]-(n-2)B-\frac{1}{2}\big(B_{tt}+(n-2)f_t B_t\big).
\end{aligned}
\end{equation}
By the Gauss equation and the conformal change of the scalar curvature,
\begin{equation*}
\operatorname{tr}\mathcal R_\tau
=R_{e^{\tau B}\sigma}-\frac{\tau^2}{4}|B_t|^2
-(n-1)\bigl(2f_{tt}+(n-2)f_t^2\bigr)+O(\tau^3).
\end{equation*}
By the first variation of the total scalar curvature on each slice, the derivative of $\langle R_{e^{\tau B}\sigma}\rangle$ is $-\langle ((e^{\tau B}\sigma)^{-1}\operatorname{Ric}_{e^{\tau B}\sigma})\cdot B\rangle$. Differentiating once more at $\tau=0$, we obtain
\begin{equation*}
\frac{1}{2}\langle\operatorname{tr}\ddot{\mathcal{R}}\rangle
=-\frac{1}{2}\langle(D\operatorname{Ric}_\sigma[B]-(n-2)B)\cdot B\rangle-\frac{1}{4}\langle|B_t|^2\rangle.
\end{equation*}

It remains to compute $D\operatorname{Ric}_\sigma[B]-(n-2)B$ on each tensor harmonic.

\begin{lemma}\label{lem:angular-Ricci}
For each of the tensor harmonics in Lemma~\ref{lem:harmonic-decomp}, we have
\begin{equation}\label{eq:angular-Ricci}
D\operatorname{Ric}_\sigma[h]-(n-2)h
=-2q_h\,h+\frac{\operatorname{div}_{\mathbb S}\operatorname{div}_{\mathbb S}h}{n-1}\sigma,
\end{equation}
where
\begin{equation}\label{eq:TTcoeff}\eqalias{eq:Vcoeff}\eqalias{eq:Scoeff}
q_h=\begin{cases}
-\frac{\lambda}{4}&\text{for transverse-traceless tensors},\\
0&\text{for vector harmonics},\\
\frac{(n-3)\lambda}{4(n-1)}&\text{for scalar harmonics}
\end{cases}.
\end{equation}
\end{lemma}
\begin{proof}
If $h$ is transverse-traceless, take $f=t$ and $B=r^\ell h$ in \eqref{eq:polar-ricci}. Since $r^2g_0=g_{\mathrm{euc}}$ and $D\operatorname{Ric}_{\mathrm{euc}}[B]=-\frac{1}{2}\Delta B=0$, we obtain $D\operatorname{Ric}_\sigma[h]-(n-2)h=\frac{\lambda}{2}h$.

For $h=\mathcal{L}_X\sigma$, we have $D\operatorname{Ric}_\sigma[h]=\mathcal{L}_X\operatorname{Ric}_\sigma=(n-2)h$. For the normalized trace-free Hessian of $Y$, we use $\nabla^2_{\mathbb{S}}Y=\frac{1}{2}\mathcal{L}_{\nabla_{\mathbb{S}}Y}\sigma$ and the conformal change formula for the Ricci tensor to obtain
\begin{equation*}
D\operatorname{Ric}_\sigma[h]-(n-2)h =-\frac{(n-3)\lambda}{2(n-1)}h+\frac{\sqrt{K}}{n-1}Y\sigma.\qedhere
\end{equation*}
\end{proof}

Choose an orthonormal basis of tensor harmonics as in Lemma~\ref{lem:harmonic-decomp}. For each basis element $h$, the component of $B=\sum_{j=2}^J\epsilon^jH_j$ along $h$ is
\begin{equation*}
B_h=\sum_j b_j\left(\frac{r}{2}\right)^jh,\qquad
b_j=2^j\epsilon^j\langle H_j\cdot h\rangle,
\end{equation*}
where $H_j$ in the last expression is restricted to the unit sphere. The sum is over the degrees allowed for $h$ with $2j\leq n-4$.

We now take $f=\log\varrho_*(r)$, so that $f_t=-p_*=1-2\xi$. If $B=(\frac{r}{2})^jh$, then $B_t=jB$. By \eqref{eq:polar-ricci} and \eqref{eq:angular-Ricci}, the trace-free tangential part of $\dot{\mathcal R}$ is
\begin{equation*}
\left(-2q_h-\frac{j^2}{2}-\frac{n-2}{2}(1-2\xi)j\right)B
=(n-2)(j\xi-c_j)B,\qquad c_j=\frac{j(j+n-2)+4q_h}{2(n-2)}.
\end{equation*}
To collect the terms of degrees $j$ and $k$ in the second variation, set
\begin{equation}\label{eq:Ajk}
P_{jk}(\xi)=\left(q_h-\frac{jk}{4}\right)\xi(1-\xi)
-\frac{1}{2}\left[(j\xi-c_j)(k\xi-c_k)+e_{jk}\right],
\end{equation}
where
\begin{equation*}
e_{jk}=\frac{1}{4(n-2)^2}\left(2jk\left\langle|\operatorname{div}_{\mathbb S}h|^2\right\rangle
-\frac{n-4}{n-1}\left\langle|\operatorname{div}_{\mathbb S}\operatorname{div}_{\mathbb S}h|^2\right\rangle\right).
\end{equation*}

\begin{proposition}\label{prop:metric-matrices}
For $B_h$ as above, we have
\begin{equation}\label{eq:qa-pure-source}
\langle\mathcal{E}_2(B_h)\rangle
=\sum_{j,k}2^{-j-k}r^{j+k-4}P_{jk}\left(\frac{r^2}{r^2+4}\right)b_jb_k
\end{equation}
and
\begin{equation}\label{eq:qa-pure-integral}
\mathcal{Q}_S^{\mathrm{pure}}(B_h)=\frac{2^{n-2}}{n-1}\sum_{j,k} b_jb_k
\int_0^{\frac{S^2}{S^2+4}}\xi^{\frac{n+j+k-6}{2}}(1-\xi)^{\frac{n-j-k-6}{2}}(2\xi-1)P_{jk}(\xi)\,d\xi.
\end{equation}
If $h$ is transverse-traceless or of vector type, then $\mathcal{Q}_S(B_h)=\mathcal{Q}_S^{\mathrm{pure}}(B_h)$.
\end{proposition}
\begin{proof}
By \eqref{eq:polar-ricci}, $\operatorname{tr}\dot{\mathcal{R}}=\operatorname{div}_{\mathbb S}\operatorname{div}_{\mathbb S}B$ and
\begin{equation*}
|\dot{\mathcal{R}}|^2
=\left|(\dot{\mathcal{R}}_{TT})^\circ\right|^2+\frac{1}{2}|\operatorname{div}_{\mathbb S}B_t|^2+\frac{1}{n-1}(\operatorname{tr}\dot{\mathcal{R}})^2,
\end{equation*}
where the first term is the squared norm of the trace-free tangential part. For $B=B_h$, substituting the trace-free part in \eqref{eq:scalar-Schouten} gives the term $-\frac{1}{2}(j\xi-c_j)(k\xi-c_k)$ in $P_{jk}$. The divergence terms give $-\frac{1}{2}e_{jk}$ since $\frac{n}{4(n-1)}-\frac{1}{n-1}=\frac{n-4}{4(n-1)}$. Moreover,
\begin{equation*}
\frac{1}{2}\langle\operatorname{tr}\ddot{\mathcal R}\rangle
=\sum_{j,k}\left(q_h-\frac{jk}{4}\right)\left(\frac{r}{2}\right)^{j+k}b_jb_k
\end{equation*}
by \eqref{eq:angular-Ricci} and $\langle|h|^2\rangle=1$. This proves \eqref{eq:qa-pure-source}. By Lemma~\ref{lem:harmonic-decomp}, distinct basis elements have orthogonal divergences and orthogonal double divergences. Hence all mixed terms between them vanish after integration over the sphere.

Using $p_*(r)=2\xi-1$, $\varrho_*(r)=2\sqrt{\xi(1-\xi)}$ and $\frac{dr}{r}=\frac{d\xi}{2\xi(1-\xi)}$ in
\begin{equation*}
\mathcal{Q}_S^{\mathrm{pure}}(B_h)=\frac{8}{n-1}\int_0^S p_*(r)\varrho_*(r)^{n-4}r^4\langle\mathcal{E}_2(B_h)\rangle\,\frac{dr}{r}
\end{equation*}
gives \eqref{eq:qa-pure-integral}. In the first two cases of Lemma~\ref{lem:harmonic-decomp}, $\operatorname{div}\operatorname{div}B_h=0$. Hence $\mathcal{J}_S(B_h,z)=0$ by \eqref{eq:ac-nonscalar-projection} applied to each homogeneous term, and the maximum in \eqref{eq:ac-exact-Schur} is attained at $z=0$.
\end{proof}

If $j+k<n-4$, the integral in \eqref{eq:qa-pure-integral} converges as $S\to\infty$. To compute the entries over $\mathbb{Q}$, we divide by the common factor
\begin{equation*}
C_n=\frac{2^{n-8}}{n-1}B\left(\frac{n}{2},\frac{n}{2}-1\right),
\end{equation*}
where $B$ denotes the beta function. Thus the normalized entries are
\begin{equation}\label{eq:qa-pure-matrix}
M^{\mathrm{pure}}_{jk}=\frac{64}{B(\frac{n}{2},\frac{n}{2}-1)}
\int_0^1\xi^{\frac{n+j+k-6}{2}}(1-\xi)^{\frac{n-j-k-6}{2}}(2\xi-1)P_{jk}(\xi)\,d\xi.
\end{equation}

\subsection{The scalar linearized correction}
Let $Y_\ell$ be a spherical harmonic of degree $\ell\geq2$ with $\langle Y_\ell^2\rangle=1$ and let $h$ be its normalized trace-free Hessian as in Lemma~\ref{lem:harmonic-decomp}. Since $\operatorname{div}\operatorname{div}(r^jh)=\sqrt{K}\,r^{j-2}Y_\ell$, we first solve
\begin{equation}\label{eq:app-correction}
L_*(\phi_jY_\ell)=\frac{r^{j-2}}{2(n-1)}Y_\ell.
\end{equation}
We then maximize over the multiples of $\psi_\ell Y_\ell$ in \eqref{eq:ac-exact-Schur}.

\begin{proposition}\label{prop:scalar-response}
Let $B_h=\sum_j b_j(\frac{r}{2})^jh$, where $j=\ell+2,\ell+4,\dots$ and $2j\leq n-4$. A particular solution of \eqref{eq:app-correction} is given by
\begin{equation}\label{eq:particular}
\phi_j(r)=\frac{r^\ell}{r^2+4}\sum_{m=0}^{\frac{j-\ell+2}{2}}\alpha_{j,m}r^{2m}
\end{equation}
with $\alpha_{j,m}\in\mathbb{Q}$. For $S\geq4$, we have
\begin{equation*}
\left|\mathcal{Q}_S(B_h)-\mathcal{Q}_S^{\mathrm{pure}}(B_h)-C_n\sum_{j,k}M^{\mathrm{resp}}_{jk}b_jb_k\right|
\leq C\sum_j b_j^2S^{2j+4-n},
\end{equation*}
where
\begin{equation}\label{eq:qa-response-matrix}
M^{\mathrm{resp}}_{jk}=\frac{2^{n+4-j-k}(j+k)K}{B(\frac{n}{2},\frac{n}{2}-1)}\int_0^\infty\frac{r^{n+j-3}\phi_k(r)}{(r^2+4)^{n-2}}\,dr.
\end{equation}
\end{proposition}
\begin{proof}
We use the factor $(r^2+4)^{-1}$ so that all the integrals in \eqref{eq:qa-response-matrix} have the same denominator. By a direct calculation,
\begin{equation}\label{eq:qa-particular-triangular}
\begin{aligned}
&L_*\left(\frac{r^{\ell+2m}}{r^2+4}Y_\ell\right)\\
= &\frac{2r^{\ell+2m-2}Y_\ell}{(r^2+4)^2}
\left[4m(2m+2\ell+n-2)+(2m-n)(m+\ell-1)r^2\right].
\end{aligned}
\end{equation}
Multiplying \eqref{eq:app-correction} by $(r^2+4)^2$ and comparing powers of $r$ in decreasing order, we determine the $\alpha_{j,m}$ successively. Indeed, $(2m-n)(m+\ell-1)<0$ since $2m\leq j-\ell+2\leq j$ and $\ell\geq2$. The lower power in \eqref{eq:qa-particular-triangular} has zero coefficient at $m=0$.

Applying Lemma~\ref{lem:scalar-mixed} to each homogeneous term of $B_h$, we see that only the component of $z$ along $Y_\ell$ contributes to $\mathcal{J}_S(B_h,z)$. The components of degrees zero and one vanish by the normalization at the origin. By \eqref{eq:ac-DN-positive}, the maximum in \eqref{eq:ac-exact-Schur} is attained with all other components zero. Thus we can take
\begin{equation*}
z(r,\theta)=\left(\sqrt{K}\sum_j 2^{-j}b_j\phi_j(r)+a\frac{\psi_\ell(r)}{\psi_\ell(S)}\right)Y_\ell(\theta),\quad a\in\mathbb{R}.
\end{equation*}

We first compute the integral in \eqref{eq:ac-general-Green} for the particular solution. By \eqref{eq:particular}, $|\phi_j(r)|+r|\phi_j'(r)|\leq Cr^j$ for $r\geq1$. Hence
\begin{equation*}
\int_S^\infty\frac{r^{n+j-3}|\phi_k(r)|}{(r^2+4)^{n-2}}\,dr\leq CS^{j+k+2-n}.
\end{equation*}
Applying Green's formula to $\phi_jY_\ell$ and $\phi_kY_\ell$ in $B_S$ with weight $(r^2+4)^{-(n-2)}$, we obtain
\begin{equation*}
\int_0^S\frac{r^{n+j-3}\phi_k-r^{n+k-3}\phi_j}{2(n-1)(r^2+4)^{n-2}}\,dr
=\frac{S^{n-1}(\phi_j'\phi_k-\phi_k'\phi_j)(S)}{(S^2+4)^{n-2}}=O(S^{j+k+2-n}).
\end{equation*}
Since $j+k+2-n\leq-2$, the integral over $(0,\infty)$ in \eqref{eq:qa-response-matrix} is symmetric in $j,k$. Thus the coefficient obtained by symmetrizing the integral in \eqref{eq:ac-general-Green} over $(0,\infty)$ is
\begin{equation*}
\frac{32\cdot4^{n-4}}{n-1}\frac{j+k}{2}\frac{K}{2^{j+k}}
\int_0^\infty\frac{r^{n+j-3}\phi_k(r)}{(r^2+4)^{n-2}}\,dr=C_nM^{\mathrm{resp}}_{jk}.
\end{equation*}

Applying the same Green's formula with $\phi_k$ replaced by $\frac{\psi_\ell}{\psi_\ell(S)}$ and using \eqref{eq:dtN-bounds}, we have
\begin{equation*}
\int_0^S\frac{r^{n+j-3}}{2(n-1)(r^2+4)^{n-2}}\frac{\psi_\ell(r)}{\psi_\ell(S)}\,dr
=\frac{S^{n-2}}{(S^2+4)^{n-2}}\bigl(S\phi_j'(S)-d_\ell\phi_j(S)\bigr)=O(S^{j+2-n}).
\end{equation*}
At $r=S$, the particular solution and its derivative with respect to $\log r$ are bounded by $C\sum_j|b_j|S^j$. Since $\varrho_*=\frac{4S}{S^2+4}$, by \eqref{eq:ac-general-Green} and \eqref{eq:ac-boundary-quadratic} we obtain
\begin{equation*}
\begin{aligned}
&\mathcal{J}_S(B_h,z)-\varrho_*^{n-4}Q_{p_*,\varrho_*}(z,r\partial_r z)\big|_{r=S}\\
= &C_n\sum_{j,k}M^{\mathrm{resp}}_{jk}b_jb_k-\varrho_*^{n-4}a_\ell a^2
+O\left(\varrho_*^{n-4}\sum_j\bigl(b_j^2S^{2j}+|ab_j|S^j\bigr)\right).
\end{aligned}
\end{equation*}
By \eqref{eq:ac-DN-positive} and Young's inequality, the maximum over $a$ is at most $C_n\sum_{j,k}M^{\mathrm{resp}}_{jk}b_jb_k+C\varrho_*^{n-4}\sum_j b_j^2S^{2j}$. Taking $a=0$ gives the lower bound. This proves the assertion.
\end{proof}

\subsection{Negative definiteness of the limiting quadratic form}\label{sec:reproducibility}
We first consider the degrees $2j<n-4$. In this case the integrals in \eqref{eq:qa-pure-matrix} and \eqref{eq:qa-response-matrix} can all be evaluated by the same recurrence.

\begin{proposition}\label{prop:qa-218}\label{prop:arithmetic}
Let $9\leq n\leq26$. For each tensor harmonic in Lemma~\ref{lem:harmonic-decomp}, take the allowed degrees $j$ with $2j<n-4$ in increasing order. Then the matrix
\begin{equation*}
M=\begin{cases}
M^{\mathrm{pure}}&\text{for transverse-traceless and vector harmonics},\\
M^{\mathrm{pure}}+M^{\mathrm{resp}}&\text{for scalar harmonics}
\end{cases}
\end{equation*}
is negative definite.
\end{proposition}
\begin{proof}
For $0\leq 2p<n-2$ with $p$ an integer, we have
\begin{equation}\label{eq:beta-integral}
\frac{B(\frac{n}{2}+p,\frac{n}{2}-1-p)}{B(\frac{n}{2},\frac{n}{2}-1)}
=\prod_{i=0}^{p-1}\frac{n+2i}{n-4-2i}.
\end{equation}
In \eqref{eq:qa-pure-matrix}, write $(2\xi-1)P_{jk}(\xi)$ as a linear combination of $\xi^m(1-\xi)^{3-m}$, $0\leq m\leq3$. Each such term gives the ratio in \eqref{eq:beta-integral} with $p=\frac{j+k-4}{2}+m$. Here $2p\leq j+k+2<n-2$.

For \eqref{eq:qa-response-matrix}, substituting \eqref{eq:particular} gives integrals of the form
\begin{equation*}
\int_0^\infty\frac{r^{n+2p-1}}{(r^2+4)^{n-1}}\,dr
=2^{2p+1-n}B\left(\frac{n}{2}+p,\frac{n}{2}-1-p\right),
\end{equation*}
where $p=\frac{j+\ell-2}{2}+m$ and $2p\leq j+k$. Thus all entries of $M$ are rational.

For each $n$ and $\ell\geq2$, the smallest degrees are $\ell$, $\ell+1$ and $\ell+2$ in the three cases, respectively. This gives $90$, $72$ and $56$ matrices. At step $i$ of symmetric elimination we take $p_i=M_{ii}$ and replace $M_{jk}$ by
\begin{equation*}
M_{jk}-\frac{M_{ji}M_{ik}}{p_i}\quad\text{for }j,k>i.
\end{equation*}
All file paths below are relative to the ancillary directory \texttt{anc/} in the arXiv source archive. The computation over $\mathbb{Q}$ in \path{verification/verify_coefficients.py} gives $p_i<0$ for all $430$ pivots of the $218$ matrices. Equivalently, the leading principal minors of order $i$ have sign $(-1)^i$, which we also verify by the Bareiss algorithm~\cite{Bareiss} after clearing denominators. Hence $M$ is negative definite.
\end{proof}

\begin{remark}
For $n=13$ and $\langle|h|^2\rangle=1$, we have
\begin{equation*}
\begin{array}{c|c|c}
\text{Type of }h &(\ell,j)&\displaystyle\lim_{S\to\infty}\mathcal{Q}_S(r^jh)\\ \hline
\text{Transverse-traceless}&(3,3)&-\frac{7293}{16}\pi\\[3pt]
\text{Vector}&(2,3)&-\frac{10881}{176}\pi\\[3pt]
\text{Transverse-traceless}&(4,4)&-\frac{184756}{3}\pi\\[3pt]
\text{Vector}&(3,4)&-\frac{321776}{33}\pi\\[3pt]
\text{Scalar}&(2,4)&-\frac{29106025}{16038}\pi
\end{array}
\end{equation*}
For example, if $(\ell,j)=(2,4)$ in the scalar case, then
\begin{equation*}
M^{\mathrm{pure}}_{44}=-\frac{82893824}{6237}\quad\text{and}\quad M^{\mathrm{resp}}_{44}=-\frac{19317376}{2187}.
\end{equation*}
Since $C_{13}=\frac{21\pi}{65536}$ and $r^4=2^4(\frac{r}{2})^4$, the last entry is $2^8C_{13}(M^{\mathrm{pure}}_{44}+M^{\mathrm{resp}}_{44})$.
\end{remark}

\subsection{The critical logarithmic coefficient}
If $2J=n-4$, the integral defining the $(J,J)$ entry of $\mathcal{Q}_S^{\mathrm{pure}}$ diverges logarithmically. We compute the coefficient of $\log S$.

\begin{lemma}\label{lem:critical-log}
Suppose that $8\leq n=2J+4\leq26$. Fix $h$ as in Lemma~\ref{lem:harmonic-decomp} with $\langle|h|^2\rangle=1$ such that $J$ is an admissible degree. Let $B_h=\sum_{j\leq J}b_j(\frac{r}{2})^jh$ and $b=(b_j)_{j\leq J}$. Then for all $S\geq4$,
\begin{equation}\label{eq:qa-critical-log}
\left|\mathcal{Q}_S^{\mathrm{pure}}(B_h) +\frac{2^{n-2}}{n-1}((J-c_J)^2+e_{JJ})b_J^2\log S\right|\leq C|b|^2.
\end{equation}
In all three cases $(J-c_J)^2+e_{JJ}>0$. For scalar harmonics,
\begin{equation}\label{eq:qa-critical-scalar-square}
(J-c_J)^2+e_{JJ} =\frac{\left(J^2-\frac{\lambda}{n-1}\right)^2}{4(n-2)^2}>0.
\end{equation}
The terms in $\mathcal{Q}_S(B_h)$ involving the scalar correction and the boundary data are bounded by $C|b|^2$ for all sufficiently large $S$.
\end{lemma}
\begin{proof}
In \eqref{eq:qa-pure-integral} only the entry $j=k=J$ has exponent $-1$ on $1-\xi$. Since
\begin{equation*}
\int_0^{\frac{S^2}{S^2+4}}\frac{d\xi}{1-\xi}=2\log S+O(1),\qquad
P_{JJ}(1)=-\frac{1}{2}\left((J-c_J)^2+e_{JJ}\right),
\end{equation*}
we obtain \eqref{eq:qa-critical-log}. For transverse-traceless and vector harmonics, $q_h\leq0$, $e_{JJ}\geq0$ and
\begin{equation*}
J-c_J=\frac{J(n-2-J)-4q_h}{2(n-2)}>0.
\end{equation*}
For scalar harmonics, the squared norms of $\operatorname{div}_{\mathbb S}h$ and $\operatorname{div}_{\mathbb S}\operatorname{div}_{\mathbb S}h$ in $L^2(\mathbb S^{n-1},\mu)$ are $\frac{K}{\lambda}$ and $K$, respectively. Substituting these values and $n=2J+4$ in the definitions of $c_J$ and $e_{JJ}$ gives \eqref{eq:qa-critical-scalar-square}. Since $\ell\leq J-2$, we have $\lambda=\ell(\ell+2J+2)<(2J+3)J^2$. The last assertion follows from Proposition~\ref{prop:scalar-response} since $2j+4-n\leq0$.
\end{proof}

We now combine the estimates for the three types of spherical harmonics.

\begin{corollary}\label{cor:qa-critical-coefficient}
Let $8\leq n\leq26$ and $J=\lfloor\frac{n-4}{2}\rfloor$. On the space of sums of symmetric homogeneous polynomial tensors $H_j$ of degree $j\geq2$ satisfying \eqref{eq:normal-tensors} and $2j<n-4$, $\mathcal{Q}_S$ converges to a negative definite quadratic form as $S\to\infty$.

If $2J=n-4$, then for some $\kappa>0$ and all sufficiently large $S$,
\begin{equation*}
\mathcal{Q}_S(H_J)\leq(C-\kappa\log S)\|H_J\|^2.
\end{equation*}
The coefficients of the mixed terms involving $H_j$ and $H_J$ with $j<J$ remain bounded as $S\to\infty$.
\end{corollary}
\begin{proof}
By Section~\ref{sec:angular-variation}, there are no mixed terms between distinct tensor harmonics in $\mathcal{Q}_S^{\mathrm{pure}}$. For each normalized trace-free Hessian $h$ of $Y_{\ell m}$, only the component of $z$ along $Y_{\ell m}$ contributes to $\mathcal{J}_S(B_h,z)$ by Lemma~\ref{lem:scalar-mixed}. Since \eqref{eq:linear-correction} and \eqref{eq:ac-boundary-quadratic} separate in spherical harmonics, we can maximize over these components independently.

For each tensor harmonic $h$, if $2j<n-4$ for every degree in $B_h$, Propositions~\ref{prop:metric-matrices} and~\ref{prop:scalar-response} give
\begin{equation*}
\lim_{S\to\infty}\mathcal{Q}_S(B_h)=C_n\sum_{j,k}M_{jk}b_jb_k,
\end{equation*}
where $M$ is negative definite by Proposition~\ref{prop:qa-218}.

If $2J=n-4$, Lemma~\ref{lem:critical-log} gives a strictly negative coefficient of $b_J^2\log S$ whenever $J$ occurs in the sum. The remaining coefficients are bounded by the same lemma. Summing over the orthonormal basis proves both assertions.
\end{proof}

\begin{remark}\label{lem:low-eight-core}
If $n=8$, then only the transverse-traceless harmonics of degree two occur. In this case $J-c_J=2$, $e_{JJ}=0$ and $r^2=4(\frac{r}{2})^2$. Thus \eqref{eq:qa-critical-log} gives
\begin{equation}\label{eq:low-eight-log}
\mathcal{Q}_S(\epsilon^2H_2)=-\frac{4096}{7}\epsilon^4\|H_2\|^2\log S+O(\epsilon^4\|H_2\|^2).
\end{equation}
In terms of the Weyl tensor at $o$, we have
\begin{equation*}
(H_2)_{ij}(\theta)=-\frac{1}{3}\sum_{k,l=1}^n(W_g)_{ikjl}(o)\theta^k\theta^l,\quad
\|H_2\|^2=\frac{|W_g(o)|^2}{480}.
\end{equation*}
The first identity follows from $\operatorname{Ric}_{g_o}(o)=0$. The second follows from the first Bianchi identity and
\begin{equation*}
\langle\theta^i\theta^j\theta^k\theta^l\rangle=\frac{\delta_{ij}\delta_{kl}+\delta_{ik}\delta_{jl}+\delta_{il}\delta_{jk}}{n(n+2)}.
\end{equation*}
\end{remark}

The program \path{verification/verify_coefficients.py} evaluates \eqref{eq:qa-pure-matrix} in both $\xi$ and $r$ and computes the same entries directly from \eqref{eq:scalar-Schouten} using the first three moments of $2\xi-1$ with respect to the beta weight. It checks \eqref{eq:app-correction} by substitution and verifies the symmetry in \eqref{eq:qa-response-matrix}, including the entries with $j=J$ or $k=J$ if $2J=n-4$. It writes the matrices, pivots, leading principal minors and all $75$ logarithmic coefficients in \eqref{eq:qa-critical-log} to \path{verification/exact_coefficients.json}.

\end{document}